\documentclass[11pt,a4paper]{article}
\usepackage[margin=2.6cm]{geometry}
\usepackage{amsmath,amssymb,amsthm,booktabs,graphicx,microtype}
\usepackage{units}    %
\usepackage{enumitem} %
\usepackage{float}    %
\usepackage{placeins} %
\usepackage{xcolor}
\usepackage{subcaption} %
\usepackage{iftex}
  \usepackage[utf8]{inputenc}
  \usepackage[T1]{fontenc}
  \usepackage{lmodern}
  \usepackage{newunicodechar}
  \newunicodechar{∀}{\ensuremath{\forall}}
  \newunicodechar{∃}{\ensuremath{\exists}}
  \newunicodechar{∈}{\ensuremath{\in}}
  \newunicodechar{∧}{\ensuremath{\wedge}}
  \newunicodechar{∨}{\ensuremath{\vee}}
  \newunicodechar{≠}{\ensuremath{\neq}}
  \newunicodechar{≤}{\ensuremath{\leq}}
  \newunicodechar{→}{\ensuremath{\to}}
  \newunicodechar{•}{\ensuremath{\bullet}}
  \newunicodechar{₁}{\ensuremath{{}_1}}
  \newunicodechar{₂}{\ensuremath{{}_2}}
  \newunicodechar{ℕ}{\ensuremath{\mathbb{N}}}
  \newunicodechar{ℝ}{\ensuremath{\mathbb{R}}}
  \newunicodechar{ℤ}{\ensuremath{\mathbb{Z}}}
\usepackage[colorlinks=true,linkcolor=black,citecolor=black,urlcolor=black]{hyperref}
\definecolor{newc}{rgb}{0,0,0.85}

\theoremstyle{plain}
\newtheorem{theorem}{Theorem}[section]

\newtheorem{corollary}[theorem]{Corollary}
\theoremstyle{definition}
\newtheorem{definition}[theorem]{Definition}
\newtheorem{remark}[theorem]{Remark}
\newcommand{\T}{\mathbb{T}}
\newcommand{\R}{\mathbb{R}}
\newcommand{\Z}{\mathbb{Z}}
\newcommand{\IR}{\mathbb{R}}
\newcommand{\IZ}{\mathbb{Z}}
\newcommand{\IT}{\mathbb{T}}
\date{\today}

\title{Explicit examples of dispersing billiards on the torus with finite horizon and no corner points}
\author{Péter Nándori\\ {\small The Edgestream Group, with its principal office in Princeton, NJ} \and Imre Péter Tóth\\ {\small Institute of Mathematics,}\\ {\small Budapest University of Technology and Economics,}\\ {\small Egry József u.~1, Budapest 1111, Hungary}}

\begin{document}

\maketitle

\begin{abstract}
We show explicit examples of dispersing billiard configurations on the torus that simultaneously have finite horizon and no corner points, in dimensions 3 and 4.
In dimension 3, some of these configurations consist of balls of equal radii.
The existence of such configurations is known from \cite{BoTa,HZ}, but no explicit examples have been published until recently.
\end{abstract}

\section{Introduction}

We are looking for a locally finite configuration of bodies in $\IR^d$, which is $\IZ^d$-periodic, consists of strictly convex closed bodies (in our case just balls), such that the bodies are pairwise disjoint (meaning ``no corner points'') and such that every line in $\IR^d$ intersects the interior of at least one of them (meaning ``finite horizon''; a line that only touches some of the bodies is a free flight, since a tangential collision does not change the direction of motion).

In dimension $d=2$ this is easy: e.g. a disk with radius $0.4$ centred at $(0,0)$ and one with radius $0.15$ centred at $(1/2,1/2)$, repeated $\IZ^2$-periodically, will do. However, in dimension $d=3$ the problem is much harder.

The first known example was found in 2012 by the second author of the present paper. It contains $35$ balls per unit cell, and it was found by systematic experimenting ``by hand'' with how to add more and more balls to block all possible lines. This construction was not published at the time, mainly because it was not good enough for the specific motivation in mind (see below).

The recent developments in AI-assisted mathematics opened new perspectives in the systematic search for examples, which could be ``better'' in some sense or the other. In this paper we present such improvements, found with extensive use of AI systems prompted by the first author. In dimension~$3$ we give a configuration of $7$ balls on $\IT^3$ and one of $8$ balls of equal radii (Theorems~\ref{thm:seven} and~\ref{thm:eight}); on tori $\IR^3/\Lambda$ with other lattices $\Lambda$, $5$ balls suffice, and $7$ balls of equal radii (Theorems~\ref{thm:five} and~\ref{thm:seveneq}). In dimension~$4$ we give a configuration of $774$ balls on $\IT^4$ (Theorem~\ref{thm:d4}). We also show that at least $4$ balls are needed on $\IT^3$, and at least $5$ if the radii are equal (Theorem~\ref{thm:lower}). All of these results are verified in the Lean proof assistant. While we were finalizing this manuscript, P.~Eslami provided another explicit example in dimension~$3$ (with unequal radii, $38$ balls), with the help of AI \cite{Eslami}.

\subsection{General motivation}

A mathematical billiard is a dynamical system describing the motion of a point particle flying freely in the plane or in higher dimensional space (that is, moving uniformly) among certain obstacles, and bouncing back elastically when it reaches an obstacle. In most cases the space considered is the Euclidean space $\IR^d$ or the flat torus $\IT^d=\nicefrac{\IR^d}{\IZ^d}$. In this latter case, the process can roughly be pictured as motion of the particle in $\IR^d$ with a periodic configuration of scatterers.\footnote{The main advantage of considering $\IT^d$ is that so the constant energy phase space is compact with a finite natural invariant measure.}

Such a billiard configuration is called \emph{dispersing} if the obstacles, also called \emph{scatterers} are strictly convex from the inside -- at least piecewise, -- resulting in high sensitivity of the trajectory on the initial conditions, which translates into a quite well understood hyperbolicity of the billiard dynamical system. 

One of the many difficulties in the study of billiard systems is the presence of \emph{singularities}: for a convex obstacle it is unavoidably possible that one trajectory barely hits it in a `grazing' way, while a nearby other trajectory barely misses it, causing a big difference in behaviour.

However, above these unavoidable grazing collisions, there are further possible difficulties if the scatterer configuration is unlucky. One of them is \emph{infinite horizon}, meaning that an arbitrarily long (and thus even an infinitely long) free flight is possible without hitting any scatterer. This 
also means that infinitely many singularities accumulate at a single phase point -- or, equivalently, infinitely many scatterers can be hit from a single starting configuration point by only modifying the initial velocity a little.

Another such `unlucky' circumstance can be the presence of \emph{corner points}, when two smooth convex pieces of the scatterer wall meet to form a corner. This results in trajectories of nearby initial states not only behaving very differently, but also ending up very far from each other already in a short time.\footnote{In the usual language of billiard dynamics: not only the billiard map, but also the billiard flow will be discontinuous.}

For a detailed discussion of dispersing billiards and their basic properties, we suggest the reader to look at \cite{chemar}, but we note that this is not needed to understand the results of the present paper. 

It is no surprise that many proofs of statistical properties of dispersing billiards \emph{assume} that the horizon is finite (i.e. there is no infinite horizon), and that there are no corner points. In the classical book \cite{chemar}, which only studies the planar ($2$-dimensional) case, such billiard configurations are called ``category A'' (see Definition~\ref{def:catA} for the precise definition in any dimension, used in Section~\ref{sec:few}), and most of the discussion in that book applies to this case only.

So it is a natural demand to look at specific examples of such configuration, if for no other reason, then for numerical simulations. It turned out that this is not so easy in dimension 3 (not to speak of 4 and above), and the first naive attempts to construct an example by hand failed. As an example, \cite{sanders} mentions the failure to find a specific example as the reason for not being able to conduct numerical experiments.

\subsection{Specific motivation: sub-expansion complexity}
\label{sec:subexpansion}

One of the very few rigorous results about mixing in higher dimensional billiards is \cite{BT}, which claims exponential decay of correlations for the billiard map on the flat torus in any dimension, assuming a dispersing billiard configuration with finite horizon and no corner points. However, that result has yet another assumption called \emph{sub-expansion complexity} of the singularity structure, which we now discuss vaguely. For a precise description see \cite{BT}.

Many proofs of statistical properties in hyperbolic systems build on the study of unstable manifolds as they grow longer and longer as time evolves. In the case of hyperbolic systems \emph{with singularities}, this is not so obvious: unstable manifolds are expanded locally as time evolves, but they are also occasionally cut by singularities, hampering their growth. The phenomenon is explained excellently in \cite{chemar}, Section 5.9. However, in many cases it is observed that ``expansion beats fractioning'', meaning that short unstable manifolds grow up and remain long, despite being cut regularly by singularities. One possible reason behind that phenomenon, observed on many systems, is the limited ``complexity'' of the singularity system, as follows:

For a dynamical system map $T:M\to M$ with singularities, for $n=1,2,\dots$ we define $K(n)$ as the maximum number of components into which the singularities of the iterate $T^n$ can cut a small neighbourhood of a phase point $x\in M$. We call $K(n)$ the \emph{complexity} of the singularities of $T^n$. Many proofs of statistical properties in hyperbolic systems with singularities depend on the observation that
\[K(n) < \lambda^n \text{ for $n$ big enough,}\]
where $\lambda>1$ is the smallest possible expansion in one step in the unstable directions: this is the property called \emph{sub-expansion complexity}.

For example, in $2$ dimensional dispersing billiards with finite horizon and no corner points, this is easily satisfied since $K(n)$ is at most linear (see e.g. \cite{chemar}).

Also the result of \cite{BT} in $3$ and higher dimensions relies on this property, but there it has to be \emph{assumed}, because it is not known to hold in general. It is natural to expect that the property holds for typical systems (see below), but there is no proof of this. What is even worse:
\begin{itemize}
 \item It is known that $K(n)$ does grow exponentially, and even faster than $\lambda^n$ in some examples, see \cite{expcompl},
 \item not a single specific example is known, where sub-expansion complexity holds, and
 \item not even the existence of a single system with sub-expansion complexity is known.
\end{itemize}
For that reason, the construction of any example would be specially interesting.

The reason to expect \emph{typical} systems to be good is simple dimension counting. For a $3$-dimensional system, the billiard map phase space is $4$ dimensional. Singularities are $1$ co-dimensional, meaning $3$ dimensions. Phase points which are \emph{twice singular} form a $2$-dimensional submanifold. And so on: phase points that are $3$ times singular are expected to form $1$ dimensional curves, phase points that are $4$ times singular are expected to be isolated points, and phase points that are $5$ times singular are expected not to exist, \emph{unless there is some unlucky coincidence} in the submanifolds that need to be intersected. In this case, $K(n)\le 2^4=16$, bounded and clearly sub-expansion.

Unfortunately, this heuristic argument could not be turned into a proof so far. On the other hand, it gives a possible strategy to find specific examples with sub-expansion complexity:

If we are able to check that no trajectory is more than $4$ times singular in $n_0$ steps with $\lambda^{n_0}>16$, then the system has sub-expansion complexity. If the surfaces of the scatterers are algebraic manifolds (e.g. spheres), then this boils down to checking the non-solvability of finitely many systems of algebraic equations, which is an algorithmic task. 

So, to carry out this project, we would need a specific example of a $3$-dimensional configuration of spheres, with finite horizon and no corner points, \emph{and} also $\lambda^{n_0}>16$ for some reasonably small $n_0$. As we will see, we don't have such an example yet, but the possibility of AI-assisted search is promising.

\section{First construction, found without AI assistance}

\subsection{Construction}

The configuration consists of $35$ spheres on the torus $\IT^3=\nicefrac{\IR^3}{\IZ^3}$, in $6$ categories. We concentrate on the unit cell $[-1/2,1/2]^3\subset\IR^3$, a cube with centre at the origin. The centres of the spheres are:
\begin{enumerate}
 \item the centres of the faces: there are $3$ of these due to periodicity,
 \item the corners (there is actually only one corner, due to periodicity).
\end{enumerate}
The radius of these is $0.353$, which is slightly less than $\frac{\sqrt{2}}{4}$, meaning that these spheres nearly touch each other.
\begin{enumerate}[resume]
 \item the middle points of the edges (there are $3$, due to periodicity). For these the radius is $0.146$, meaning again that these spheres nearly touch those at the corners, and also those at the centres of the faces.
 \item quarter points of the diagonals (there are $8$ such points for the $4$ diagonals): for these, the radius is $0.079$
 \item $12$ carefully selected points from the $48$ permutations of $\left(\pm\frac18,\pm\frac38,\pm\frac{\sqrt{2}}{4}\right)$. The radius for these is $0.04$. With this radius we could not take all the 48 spheres, because there would be overlaps. However, these $12$ are sufficient:
 \[
\begin{pmatrix}
-\frac18 & -\frac{\sqrt{2}}{4} & -\frac38 \\
-\frac{\sqrt{2}}{4} & -\frac18 & -\frac38 \\
-\frac18 & -\frac{\sqrt{2}}{4} & \frac38 \\
-\frac{\sqrt{2}}{4} & -\frac18 & \frac38 \\
-\frac38 & \frac{\sqrt{2}}{4} & -\frac18 \\
-\frac18 & \frac38 & -\frac{\sqrt{2}}{4} \\
\frac{\sqrt{2}}{4} & -\frac18 & -\frac38 \\
-\frac18 & \frac38 & \frac{\sqrt{2}}{4} \\
\frac{\sqrt{2}}{4} & -\frac18 & \frac38 \\
\frac38 & \frac{\sqrt{2}}{4} & -\frac18 \\
\frac18 & \frac38 & -\frac{\sqrt{2}}{4} \\
\frac18 & \frac38 & \frac{\sqrt{2}}{4}
\end{pmatrix}
\] 
\item the $8$ points of the form $(\pm\rho, \pm\rho, \pm\rho)$ where $\rho:=\frac12-\frac{\sqrt{2}}{4}$. These also come with radius $0.04$.
\end{enumerate}

\subsection{No corner points}

To see that there are no corner points, one needs to check that the distance between any two centres is bigger than the sum of the radii. Since the setting is on the torus, in practice this means that Euclidean distances have to be calculated for all centre points in the unit cell $[-1/2,1/2]^3\subset\IR^3$ and its immediate neighbours. The result of the calculation is summarized in the following table. It shows the minimum distance between different spheres in the 6 possible categories.

\begin{center}
\begin{tabular}{|c||c|c|c|c|c|c|}
\hline
category & 1 & 2 & 3 & 4 & 5 & 6 \\
\hline\hline
1 & 0.001107 & 0.001107 & 0.001000 & 0.001013 & 0.002285 & 0.016748\\
\hline
2 & 0.001107 & 0.294000 & 0.001000 & 0.001013 & 0.028541 & 0.219372\\
\hline
3 & 0.001000 & 0.001000 & 0.415107 & 0.208013 & 0.043557 & 0.335005\\
\hline
4 & 0.001013 & 0.001013 & 0.208013 & 0.342000 & 0.085874 & 0.060360\\
\hline
5 & 0.002285 & 0.028541 & 0.043557 & 0.085874 & 0.170000 & 0.229176\\
\hline
6 & 0.016748 & 0.219372 & 0.335005 & 0.060360 & 0.229176 & 0.212893\\
\hline
\end{tabular}
\end{center}

These are all positive, so there are no corner points, but the minimum free flight is very short: only $0.001$

\subsection{Finite horizon}

To see that the horizon is finite, it is enough to check that no infinite free flight is possible in \emph{rational} directions -- or, equivalently, direction vectors with only integer coordinates. In fact, the difficulty is in blocking the first few directions that have small integer coordinates: directions $(0,0,1)$, $(0,1,1)$, $(1,1,1)$ and their permutations. To check finite horizon in such a direction, one can draw a projection of the configuration on the orthogonal plane (which will be a locally finite configuration), and check that the entire  plane is covered.

Here are the drawings for the above three directions. Colour code:

\noindent
Group 1: black\\
Group 2: blue\\
Group 3: green\\
Group 4: yellow\\
Group 5: magenta\\
Group 6: red

\begin{figure}[H]
 \centering
 \includegraphics[scale=0.8]{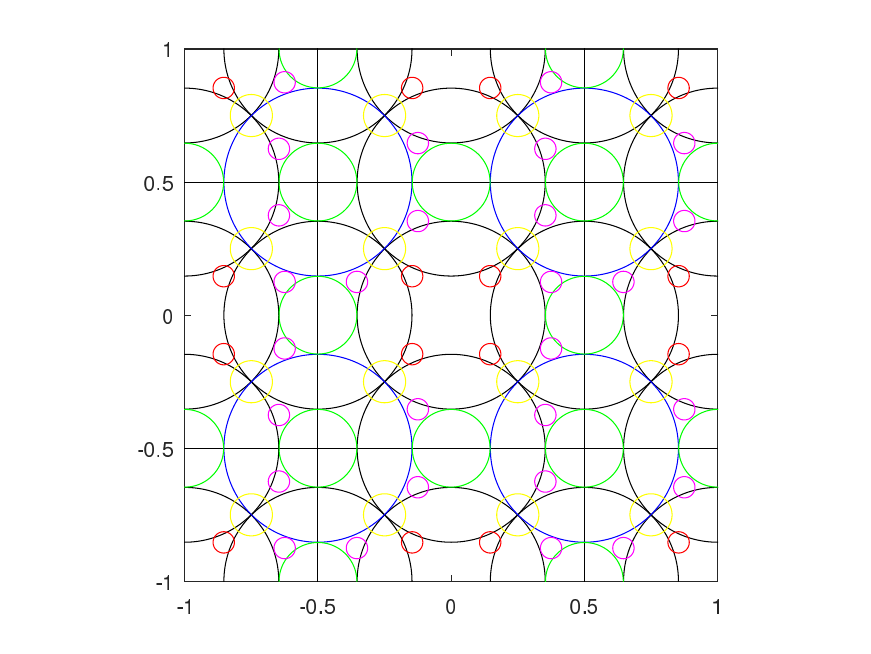}
 \caption{direction (0,0,1) -- Horizontal axis: [0 1 0] ; Vertical axis: [-1 0 0]}
\end{figure}

\begin{figure}[H]
 \centering
 \includegraphics[scale=0.8]{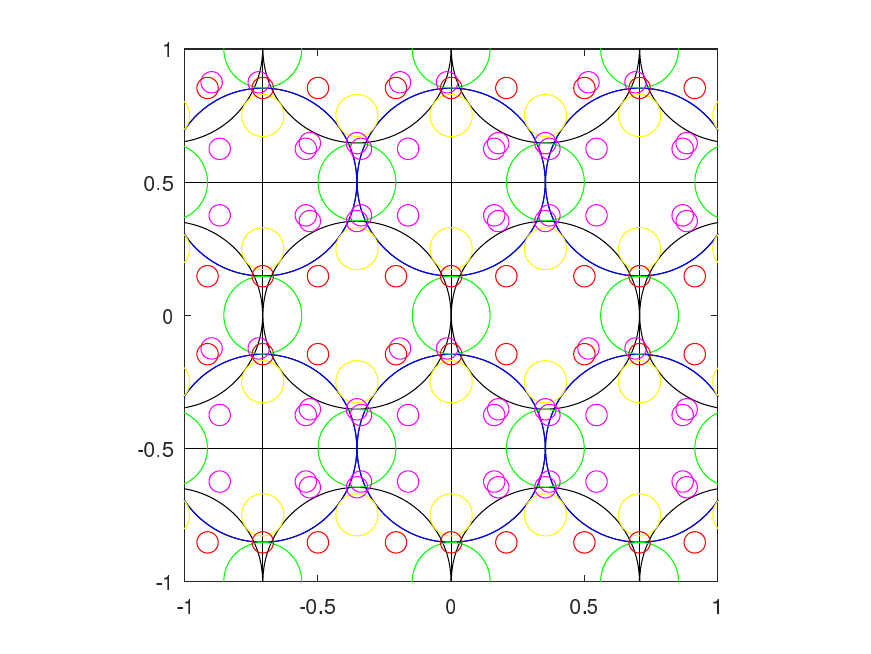}
 \caption{direction (1,1,0) -- Horizontal axis: [-0.707106781186547 0.707106781186547 0] ; Vertical axis: [0 0 1]}
\end{figure}

\begin{figure}[H]
 \centering
 \includegraphics[scale=0.8]{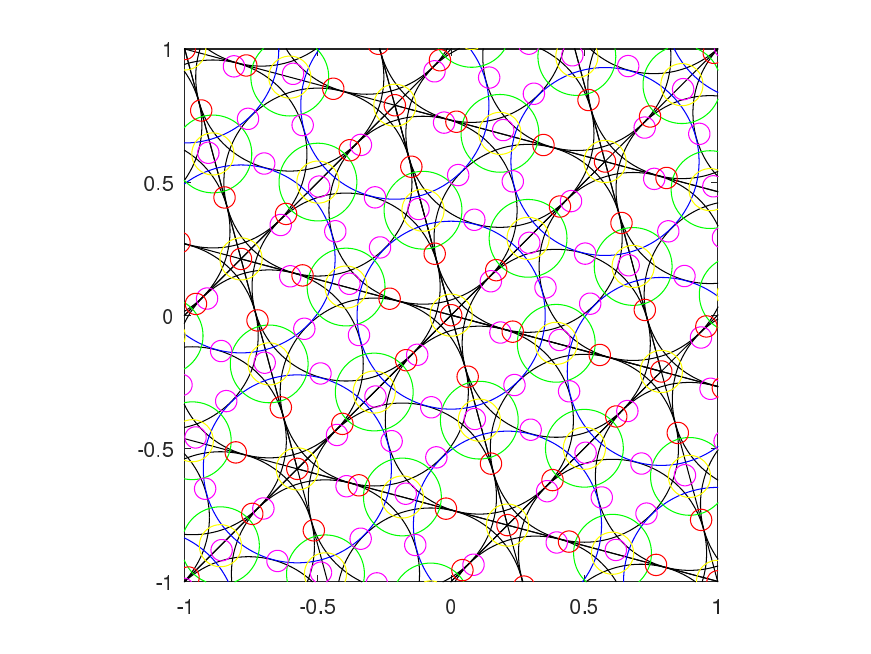}
 \caption{direction (1,1,1) -- Horizontal axis: [-0.577350269189626 0.788675134594813 -0.211324865405187] ; Vertical axis: [-0.577350269189626 -0.211324865405187 0.788675134594813]}
\end{figure}

One can see that directions $(0,0,1)$ and $(1,1,1)$ are easy to block with a few big spheres, and their permutations are also blocked for symmetry reasons. The main difficulty is blocking direction $(1,1,0)$ and its permutations: this requires the many small spheres and the careful choice of those 12 selected in group 5. To be sure, the easiest way is to draw the projections for the other directions like $(1,0,1)$, $(0,1,-1)$, etc. This is done in the Section~\ref{sec:more_drawings}.

Directions with higher integer coordinates require no further spheres to block: as the coordinates grow, the (locally finite) projection of the configuration becomes more and more dense, so blocking the direction is easier -- and, in fact, automatic by the bigger spheres. Directions (0,1,2) and (1,1,2) are drawn in Section~\ref{sec:more_drawings} as convincing examples.

\subsection{Discussion}

Although this is an explicit example of a 3D dispersing billiard with finite horizon and no corner points, it is not really good for numerical simulation purposes. The reason is that the minimum free flight is very short, resulting in very weak expansion of the unstable vectors along certain trajectories of the billiard map. In particular, an easy calculation shows that a 2-periodic trajectory bouncing back and forth between two nearby big spheres (having distance $\tau=0.001107$ and common radius $R=0.353$) has a $1$-step expansion of
\begin{equation}\label{eq:lambda}
 \lambda=1+\frac{\tau}{R}+\sqrt{\left(\frac{\tau}{R}\right)^2+2\frac{\tau}{R}}\approx 1.0824,
\end{equation}
which is pretty small.

\begin{remark}
 Note that this $\lambda$ is only an \emph{upper} bound for the smallest one-step expansion: other trajectories may behave much worse. In fact, a lower bound on the expansion is not obvious at all. Uniform hyperbolicity of the billiard map is known from \cite{BChSzT}, but there is no explicit lower bound on the expansion. The main problem is the phenomenon of ``astigmatism'', which means that near tangential collisions, one unstable direction is expanded greatly, but the other is expanded very little. So, to get uniform expansion, one needs to see that trajectories stay a fixed distance away from tangential collision in at least one of a bounded number of collisions. This is shown with a compactness argument, giving absolutely no lower bound on the distance and thus no explicit lower bound on the expansion.
\end{remark}

In particular, to carry out the project outlined in Section~\ref{sec:subexpansion}, one would need to look at all possible collision sequences of length $n_0$ with $n_0$ at least $36$ (to make $\lambda^{n_0}>16$). This would mean very many systems of algebraic equations with very high degrees: a task computationally unfeasible. To carry out the project, we would need a system with a much bigger $\lambda$.

\FloatBarrier
\section{More projections of the 1st construction}
\label{sec:more_drawings}
\begin{figure}[H]
\centering
\begin{subfigure}[t]{0.31\textwidth}\centering%
\includegraphics[width=\linewidth,trim=60 15 66 15,clip]{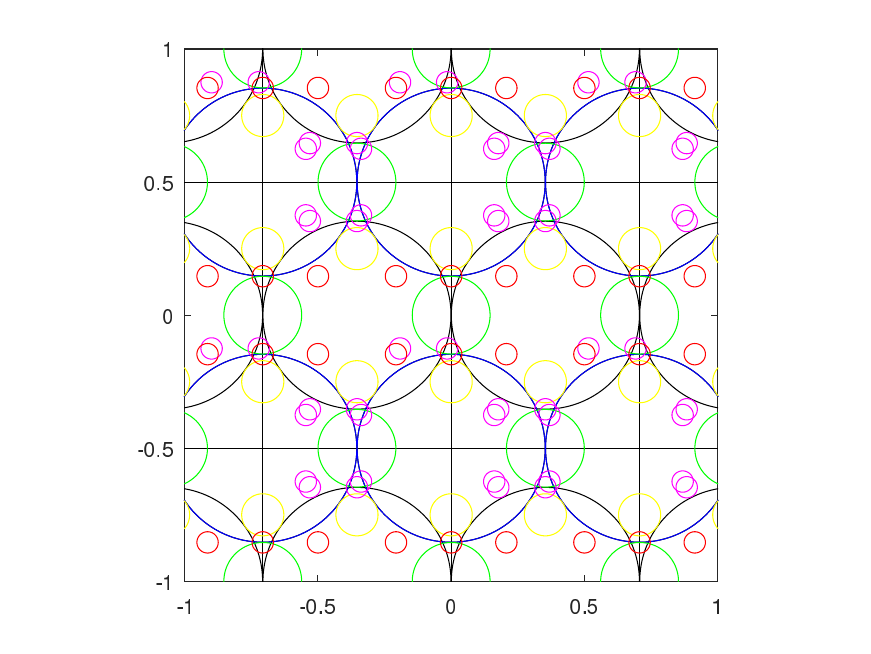}%
\caption*{\footnotesize\raggedright (a) direction $(1,-1,0)$;\\ axes $(0.707, 0.707, 0)$,\\ $(0, 0, 1)$}
\end{subfigure}\hspace{0.02\textwidth}%
\begin{subfigure}[t]{0.31\textwidth}\centering%
\includegraphics[width=\linewidth,trim=60 15 66 15,clip]{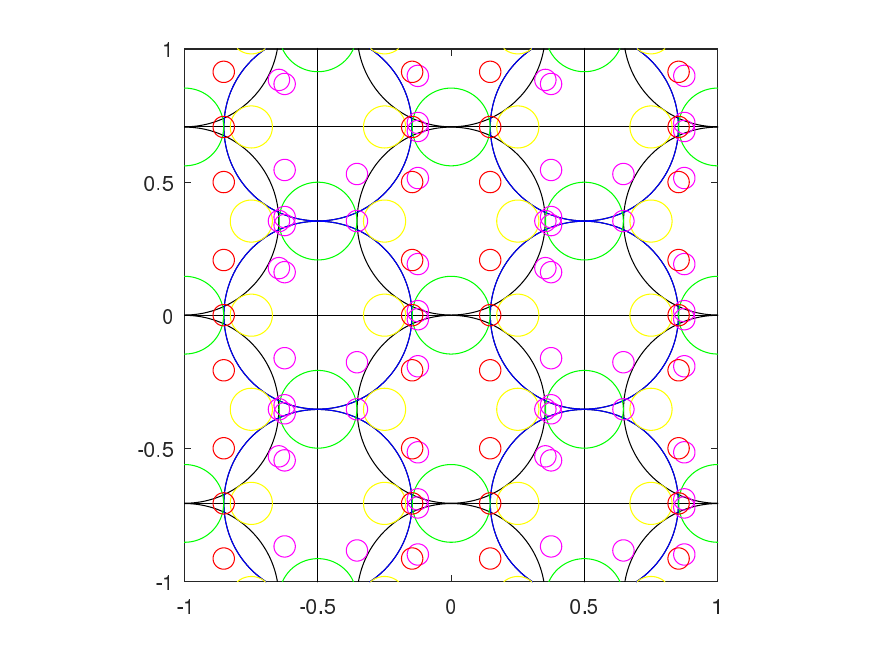}%
\caption*{\footnotesize\raggedright (b) direction $(1,0,1)$;\\ axes $(0, 1, 0)$,\\ $(-0.707, 0, 0.707)$}
\end{subfigure}\hspace{0.02\textwidth}%
\begin{subfigure}[t]{0.31\textwidth}\centering%
\includegraphics[width=\linewidth,trim=60 15 66 15,clip]{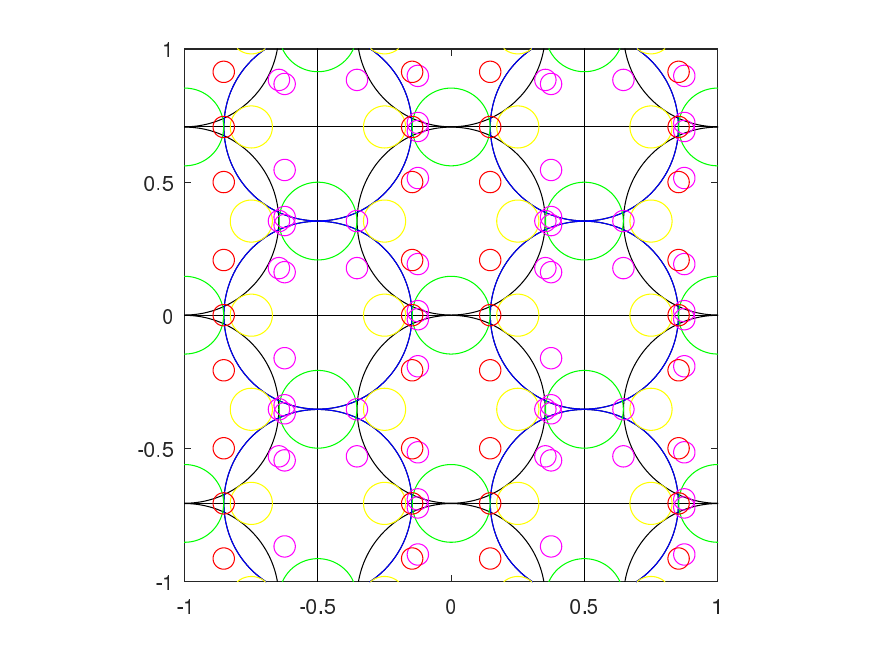}%
\caption*{\footnotesize\raggedright (c) direction $(1,0,-1)$;\\ axes $(0, 1, 0)$,\\ $(0.707, 0, 0.707)$}
\end{subfigure}\\[1ex]
\begin{subfigure}[t]{0.31\textwidth}\centering%
\includegraphics[width=\linewidth,trim=60 15 66 15,clip]{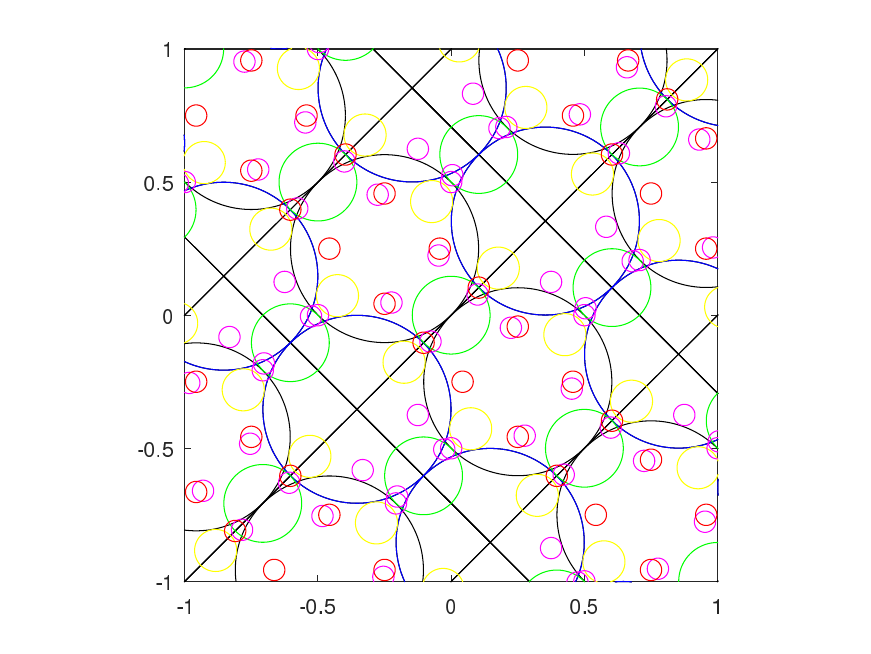}%
\caption*{\footnotesize\raggedright (d) direction $(0,1,1)$;\\ axes $(-0.707, 0.5, -0.5)$,\\ $(-0.707, -0.5, 0.5)$}
\end{subfigure}\hspace{0.02\textwidth}%
\begin{subfigure}[t]{0.31\textwidth}\centering%
\includegraphics[width=\linewidth,trim=60 15 66 15,clip]{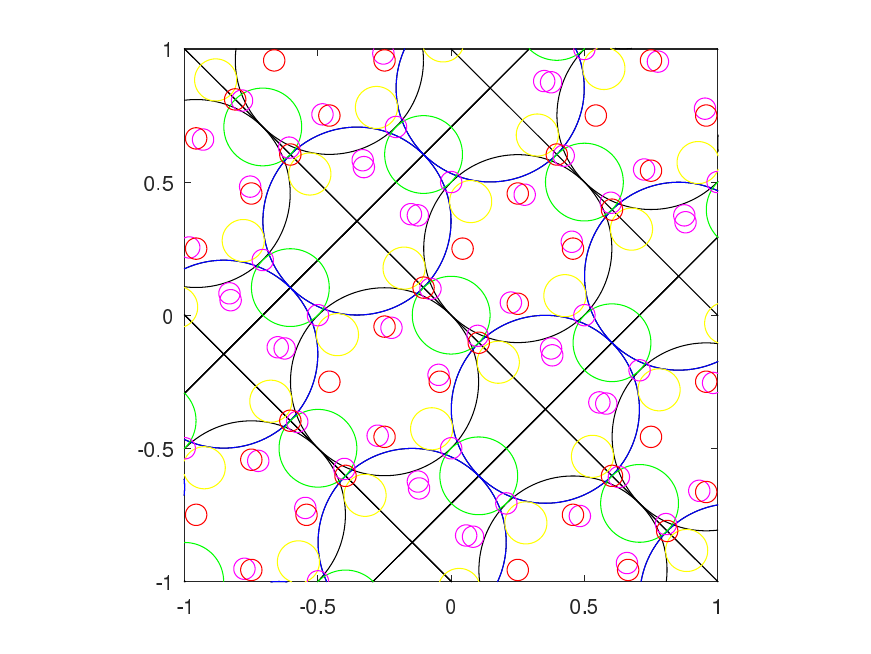}%
\caption*{\footnotesize\raggedright (e) direction $(0,1,-1)$;\\ axes $(-0.707, 0.5, 0.5)$,\\ $(0.707, 0.5, 0.5)$}
\end{subfigure}\hspace{0.02\textwidth}%
\begin{subfigure}[t]{0.31\textwidth}\centering%
\includegraphics[width=\linewidth,trim=60 15 66 15,clip]{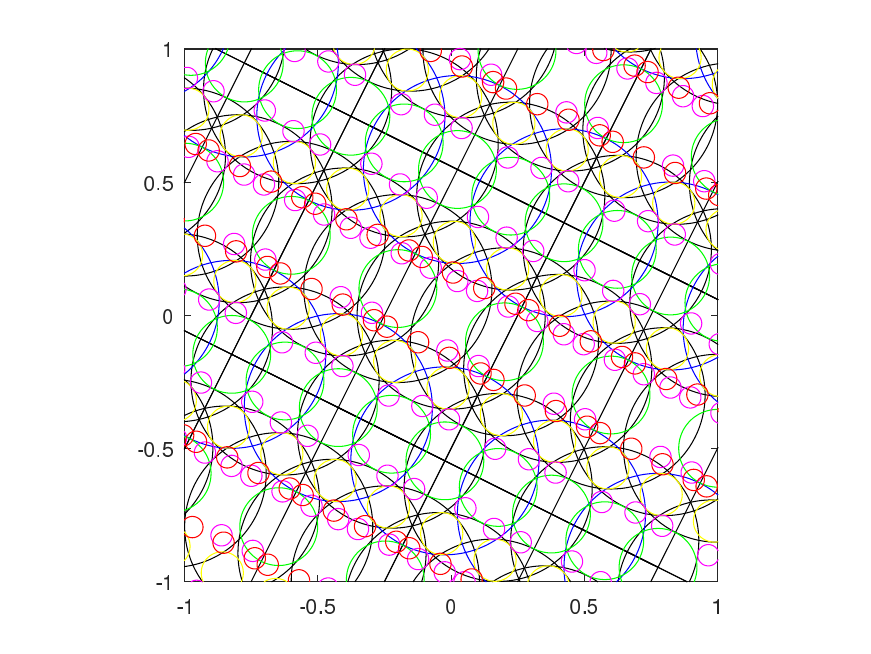}%
\caption*{\footnotesize\raggedright (f) direction $(0,1,2)$;\\ axes $(-0.447, 0.8, -0.4)$,\\ $(-0.894, -0.4, 0.2)$}
\end{subfigure}\\[1ex]
\begin{subfigure}[t]{0.31\textwidth}\centering%
\includegraphics[width=\linewidth,trim=60 15 66 15,clip]{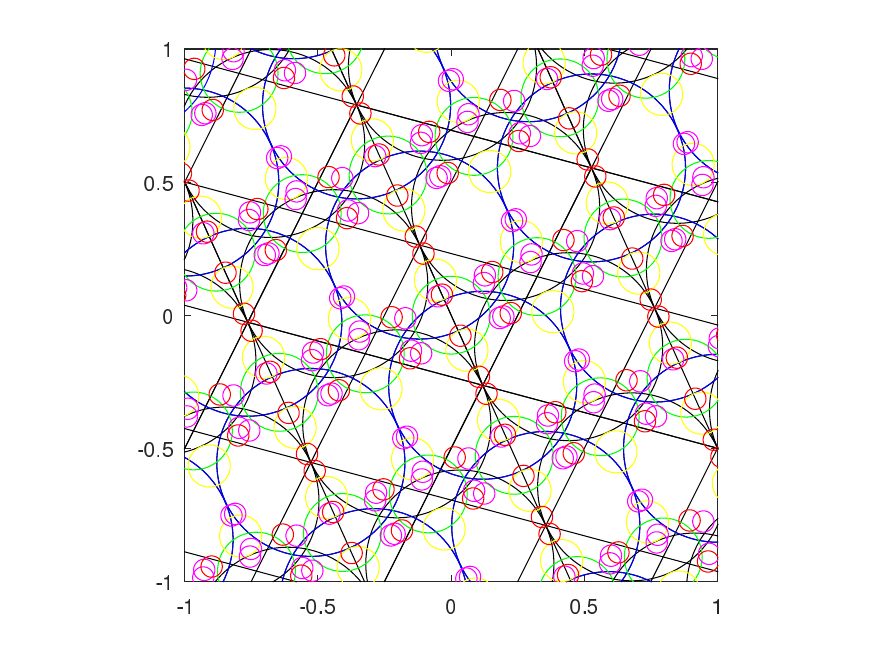}%
\caption*{\footnotesize\raggedright (g) direction $(1,1,2)$;\\ axes $(-0.408, 0.882, -0.237)$,\\ $(-0.816, -0.237, 0.527)$}
\end{subfigure}\hspace{0.02\textwidth}%
\begin{subfigure}[t]{0.31\textwidth}\centering%
\includegraphics[width=\linewidth,trim=60 15 66 15,clip]{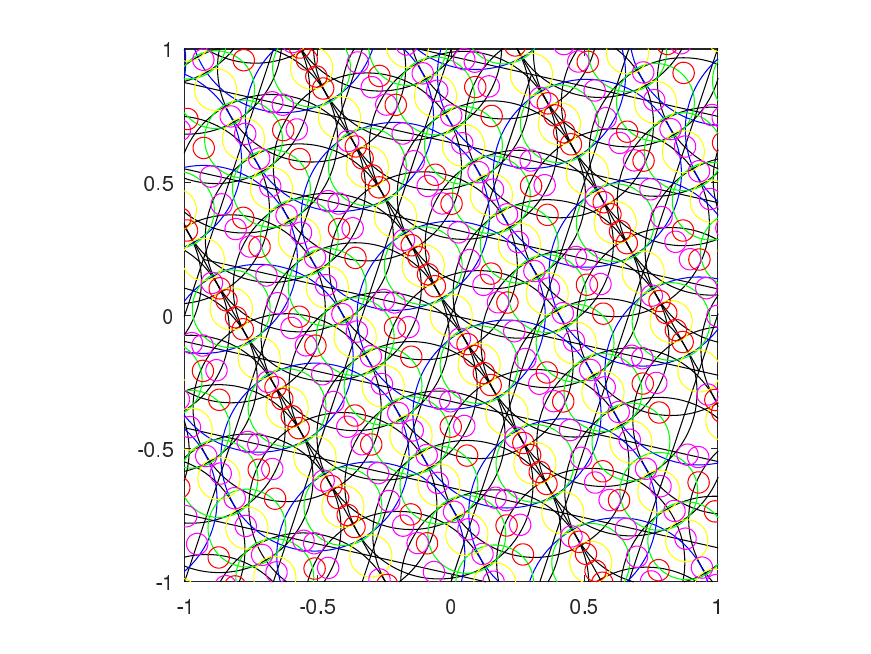}%
\caption*{\footnotesize\raggedright (h) direction $(1,1,3)$;\\ axes $(-0.302, 0.93, -0.21)$,\\ $(-0.905, -0.21, 0.371)$}
\end{subfigure}\hspace{0.02\textwidth}%
\caption{Projections of the first construction along eight further directions. Below each panel: the
direction, then the horizontal and the vertical axis (rounded to three decimals). Colour code as in
Section~2.}
\end{figure}

\FloatBarrier
\section{AI-generated constructions}

\label{sec:few}

As discussed above, we present more examples of configurations of finite horizon without corner points:
configurations that were found more recently with the help of AI.
The extensive way we used AI is described in detail in the Tool and computational resource disclosure at the end of the paper.
After an initial attempt to find more examples and verify them, we found that AI systems can do that rather
easily and generate many examples quickly. For that reason, we only present the ones that are the ``best''
among the ones that we found in the sense of using as few scatterers as possible.

\begin{definition}\label{def:catA}
Let $d\ge2$ and let $\Lambda\subset\R^d$ be a lattice. Finitely many closed balls $\bar B(c_i,r_i)$ on $\R^d/\Lambda$, that
is, the $\Lambda$-periodic family of the closed balls $\bar B(c_i+\lambda,r_i)$, $\lambda\in\Lambda$, in $\R^d$, form a
\emph{category A billiard table} on $\R^d/\Lambda$ (in the terminology of \cite{chemar}) if these closed balls are pairwise disjoint (no corner points) and
every line in $\R^d$ meets the open ball $B(c_i+\lambda,r_i)$ for some $i$ and $\lambda$ (finite horizon). For
$\Lambda=\Z^d$ it is a category A billiard table on $\T^d$.
\end{definition}
A line that only touches some balls, without entering any of them, counts as a free flight. The same convention is used in \cite{BoTa,HZ}, where finite horizon means that every
sufficiently long segment meets the interior of a scatterer.

We also pose the general
question of what is the minimum number of scatterers needed to construct category A billiard tables
under different kinds of restrictions. Versions of this question are the following.
\begin{itemize}
	\item[(Q1)] For any dimension $d \geq 2$, what is the smallest number of balls of arbitrary radii in $\mathbb T^d$
		that form a category A billiard table?
	\item[(Q2)] For any dimension $d \geq 2$, what is the smallest number of balls of common radius in $\mathbb T^d$
		that form a category A billiard table?
	\item[(Q3)] For any dimension $d \geq 2$, what is the smallest number of balls of arbitrary radii so that there is
		a lattice $\Lambda$ so that the billiard configuration in $\mathbb R^d / \Lambda$ is of category A?
	\item[(Q4)] The same as (Q3) but with equal radii.
\end{itemize}

Minimizing the number of scatterers is unlikely to help the development of hyperbolic theory, but we find the above questions interesting on their own and perhaps suitable for extensive AI assisted research.

We can only give a complete answer to the questions above in the simplest case of $d=2$. 
A single ball is not enough (Remark~\ref{rem:oneball}), and there is a specific example (see Theorem~\ref{thm:lower}) showing that
2 balls of equal radius on $\mathbb T^2$ are enough. For the case of arbitrary lattice, a single
ball of sufficiently large radius on a hexagonal lattice suffices (Remark~\ref{rem:hex}) and hence the 
answers to (Q1)--(Q4) are $2,2,1,1$ in dimension $2$.

The next step is dimension $3$, where we can only give some upper bounds by explicit constructions:
7 balls for (Q1) (Theorem~\ref{thm:seven}), 8 balls for (Q2) (Theorem~\ref{thm:eight}), 5 balls for (Q3)
(Theorem~\ref{thm:five}) and 7 balls for (Q4) (Theorem~\ref{thm:seveneq}), and some lower bounds that do not match
the upper bounds: at least 4 balls for (Q1) and at least 5 balls for (Q2) (Theorem~\ref{thm:lower}). In dimension
$4$, we give an explicit construction with 774 balls on $\T^4$ (Theorem~\ref{thm:d4}), thus giving an upper bound
on (Q1); the same configuration is periodic with respect to a larger lattice, on which it consists of 387 balls
(Corollary~\ref{cor:d4star}), and this gives an upper bound on (Q3). We don't attempt to study the other cases here.

Since the constructions as well as the lower bounds were given by AI, we also provide a formal Lean verification
(of course also completed by AI) of all theorems and corollaries of this section. Next we present the
configurations, all with explicit rational data.

\subsection{Category A billiard tables in dimension 3}\label{sec:d3}

\begin{theorem}[seven balls]\label{thm:seven}
The seven balls of Table~\ref{tab:seven} form a category A billiard table on $\T^3$.
\end{theorem}

\begin{theorem}[eight equal balls]\label{thm:eight}
The eight balls of radius $33/125$ centred at the points of Table~\ref{tab:eight} form a
category A billiard table on $\T^3$.
\end{theorem}

Theorem~\ref{thm:eight} answers, for $d=3$, Open Problem~2 of \cite{D14}, which asks for an explicit periodic
arrangement of equal-sized non-overlapping spheres with finite horizon in dimension $d\ge3$.

For (Q3) and (Q4) the lattice is part of the construction. A lattice $\Lambda=B\Z^3$ is given by a basis
$b_1,b_2,b_3$, the columns of an invertible matrix $B$, and its shape by the Gram matrix $G=B^{\mathsf T}B$, with
entries $G_{ij}=\langle b_i,b_j\rangle$. Two matrices $B$ with the same $G$ differ by an orthogonal map, which
changes nothing below, so we give $G$, with rational entries, and the centres in lattice coordinates: the point
with lattice coordinates $y\in\R^3$ is $By$. In these coordinates the distance of two points is
$\|B(y-y')\|=\sqrt{(y-y')^{\mathsf T}G\,(y-y')}$.

\begin{theorem}[five balls on a lattice torus]\label{thm:five}
Let $\Lambda_5=B\Z^3$, where $B^{\mathsf T}B$ is the matrix $G_5$ of Table~\ref{tab:five}. The five balls of radius
$r_i$ centred at the points $By_i$, with the data of Table~\ref{tab:five}, form a category A billiard table on
$\R^3/\Lambda_5$.
\end{theorem}

\begin{theorem}[seven equal balls on a lattice torus]\label{thm:seveneq}
Let $\Lambda_7=B\Z^3$, where $B^{\mathsf T}B$ is the matrix $G_7$ of Table~\ref{tab:seveneq}. The seven balls of
radius $279/1000$ centred at the points $By_i$ of Table~\ref{tab:seveneq} form a category A billiard table on
$\R^3/\Lambda_7$.
\end{theorem}

Thus five balls suffice in the setup of a general lattice for $d=3$, and seven balls of a common radius, against
seven and eight on $\T^3$. Both lattices have determinant within $2\cdot10^{-4}$ of $1$, so the tori have almost the
same volume as $\T^3$. Their basis vectors $b_1,b_2,b_3$ are their three shortest vectors. For $\Lambda_7$ they have
almost the same length ($|b_i|^2=G_{ii}\approx1.006$, $1.034$, $1.082$) and pairwise angles between $97^\circ$ and
$104^\circ$, so $\Lambda_7$ is a slightly sheared cubic lattice; for $\Lambda_5$, $|b_i|^2\approx1.019$, $1.228$,
$1.245$, with angles $64^\circ$, $63^\circ$ and $79^\circ$.
Mapping back with $B^{-1}$, which takes $\R^3/\Lambda$ onto $\T^3$ and balls to ellipsoids, Theorem~\ref{thm:five}
also gives five ellipsoids of the same shape and orientation,
$\{x:(x-y_i)^{\mathsf T}G_5\,(x-y_i)\le r_i^2\}$, that form a category A billiard table on $\T^3$.

\begin{remark}\label{rem:oneball}
For any dimension $d$, one ball never suffices in $\T^d$.
Indeed, the ball has radius $<\tfrac12$; if it is centred at $0$, the line through $(0,\tfrac12,\dots,\tfrac12)$ in direction $e_1$ stays at distance
$\sqrt{d-1}/2\ge\tfrac12$ from every point of $\Z^d$.
Likewise, one ball cannot suffice on  
$\R^d/\Lambda$, for any lattice $\Lambda$
in dimension $d=3$ by \cite{H}, and in dimension $d \geq 4$
\cite{HR}.
\end{remark}

Let $P(x,y,z)=(z,x,y)$. The seven-ball configuration of Theorem~\ref{thm:seven} is invariant under $P$ (modulo $\Z^3$); the eight-ball configuration has
no symmetry at all, and neither have the configurations of Theorems~\ref{thm:five} and~\ref{thm:seveneq}.

\begin{table}[htbp]\centering
\begin{subtable}{\textwidth}\centering
\begin{tabular}{lll}\toprule
orbit & centres (all cyclic permutations) & radius\\\midrule
$O$ & $(0,0,0)$ & $2499/5000$\\
$A$ & $(209,\,483,\,509)/1000$ & $1017/5000$\\
$B$ & $(494,\,800,\,514)/1000$ & $2069/10000$\\\bottomrule
\end{tabular}
\caption{The seven balls ($1+3+3$).}\label{tab:seven}
\end{subtable}

\bigskip
\begin{subtable}{\textwidth}\centering
\begin{tabular}{ll}\toprule
\multicolumn{2}{l}{centres $\cdot\,2000$}\\\midrule
$(232,\,1987,\,1161)$ & $(1569,\,607,\,493)$\\
$(1601,\,1610,\,131)$ & $(1217,\,582,\,1493)$\\
$(566,\,966,\,527)$ & $(1247,\,1579,\,1131)$\\
$(601,\,1962,\,164)$ & $(214,\,991,\,1527)$\\\bottomrule
\end{tabular}
\caption{The eight equal balls, radius $33/125$.}\label{tab:eight}
\end{subtable}

\caption{The data of Theorems~\ref{thm:seven} and~\ref{thm:eight}.}\label{tab:data}
\end{table}

\begin{table}[htbp]\centering
\begin{subtable}{\textwidth}\centering
\[
G_5=\begin{pmatrix}\frac{6371}{6250}&\frac{6229}{12500}&\frac{5031}{10000}\\[3pt]
\frac{6229}{12500}&\frac{30703}{25000}&\frac{11971}{50000}\\[3pt]
\frac{5031}{10000}&\frac{11971}{50000}&\frac{62239}{50000}\end{pmatrix}
\]
\begin{tabular}{ll}\toprule
$y_i\cdot50000$ & $r_i$\\\midrule
$(19807,\ 9840,\ 21183)$ & $2109/6250$\\
$(42206,\ 46878,\ 39848)$ & $2109/6250$\\
$(49529,\ 17631,\ 1730)$ & $7283/25000$\\
$(30779,\ 28577,\ 30474)$ & $7781/25000$\\
$(10248,\ 39150,\ 9134)$ & $14693/50000$\\\bottomrule
\end{tabular}
\caption{The five balls on $\R^3/\Lambda_5$: Gram matrix, lattice coordinates of the centres, radii.}\label{tab:five}
\end{subtable}

\bigskip
\begin{subtable}{\textwidth}\centering
\[
G_7=\begin{pmatrix}\frac{2011}{2000}&-\frac{241}{1000}&-\frac18\\[3pt]
-\frac{241}{1000}&\frac{517}{500}&-\frac{371}{2000}\\[3pt]
-\frac18&-\frac{371}{2000}&\frac{2163}{2000}\end{pmatrix}
\]
\begin{tabular}{ll}\toprule
\multicolumn{2}{l}{$y_i\cdot2000$}\\\midrule
$(1879,\ 1912,\ 1999)$ & $(218,\ 372,\ 1154)$\\
$(1007,\ 172,\ 475)$ & $(571,\ 1023,\ 214)$\\
$(813,\ 1583,\ 1276)$ & $(1386,\ 786,\ 1591)$\\
$(1715,\ 1242,\ 741)$ & \\\bottomrule
\end{tabular}
\caption{The seven equal balls on $\R^3/\Lambda_7$, radius $279/1000$: Gram matrix and lattice coordinates of the centres.}\label{tab:seveneq}
\end{subtable}
\caption{The data of Theorems~\ref{thm:five} and~\ref{thm:seveneq}.}\label{tab:latdata}
\end{table}

\begin{figure}[t]\centering
\includegraphics[width=0.32\textwidth]{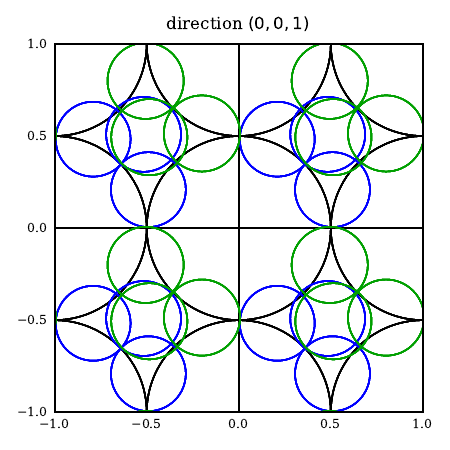}
\includegraphics[width=0.32\textwidth]{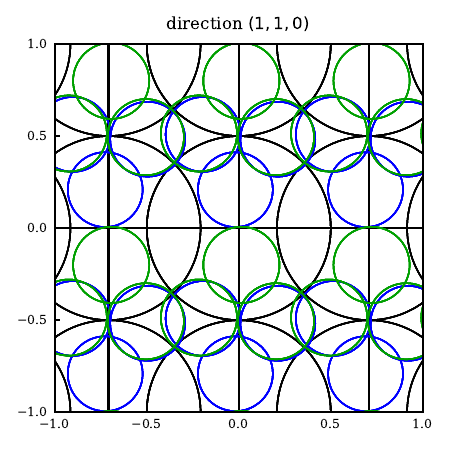}
\includegraphics[width=0.32\textwidth]{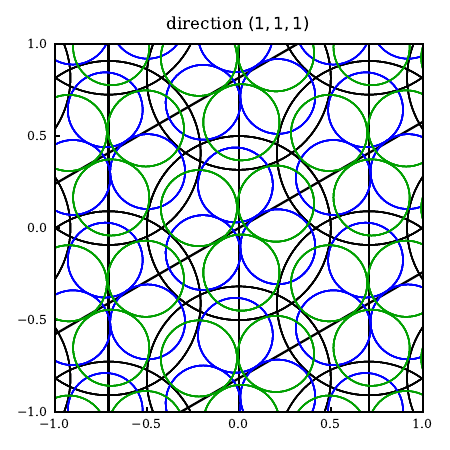}
\caption{The seven balls of Theorem~\ref{thm:seven}, projected along $(0,0,1)$, $(1,1,0)$ and $(1,1,1)$.
Colours: the ball $O$ black, orbit $A$ blue, orbit $B$ green.}\label{fig:seven}
\end{figure}

\begin{figure}[t]\centering
\includegraphics[width=\textwidth]{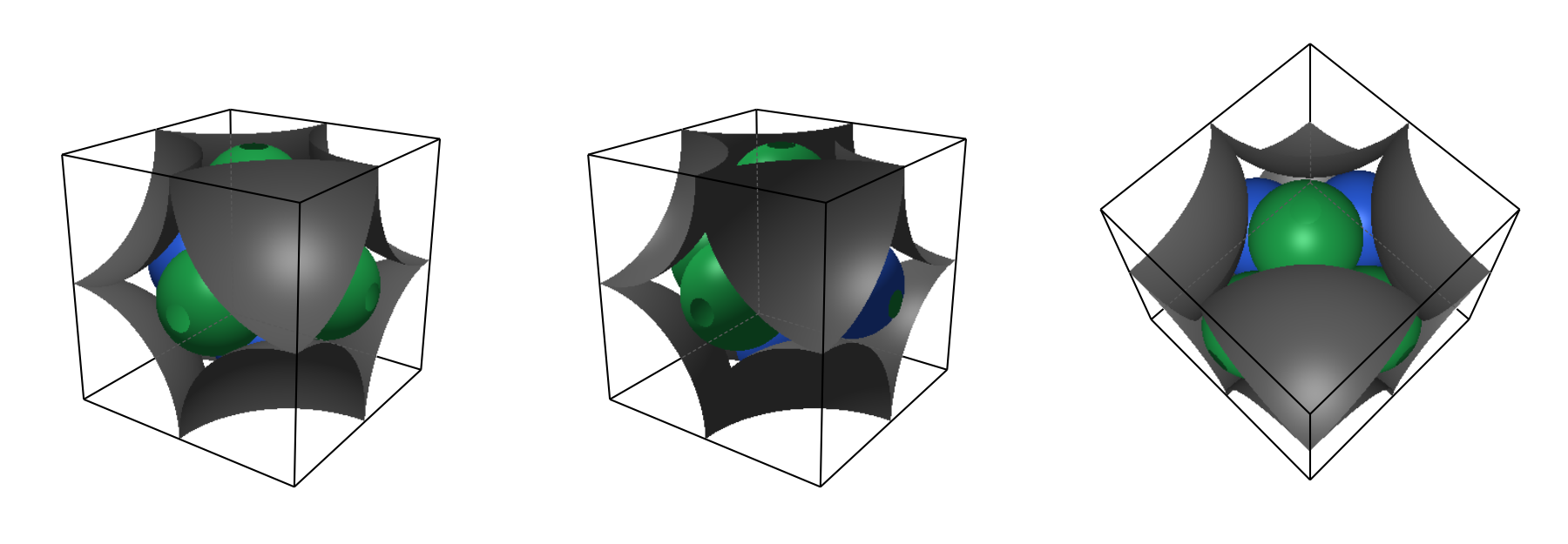}
\caption{The seven balls of Theorem~\ref{thm:seven} and their translates, clipped to the unit cube, from three angles. Colours as in Figure~\ref{fig:seven}.}\label{fig:seven3d}
\end{figure}

\begin{figure}[t]\centering
\includegraphics[width=0.32\textwidth]{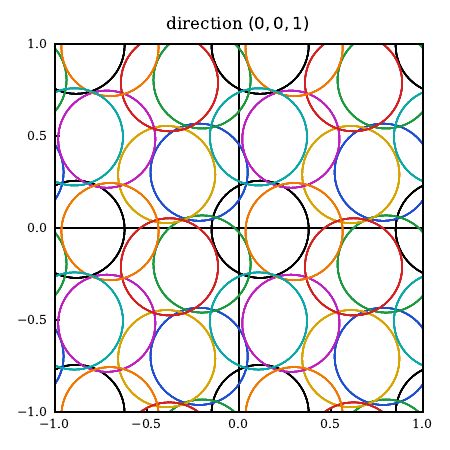}
\includegraphics[width=0.32\textwidth]{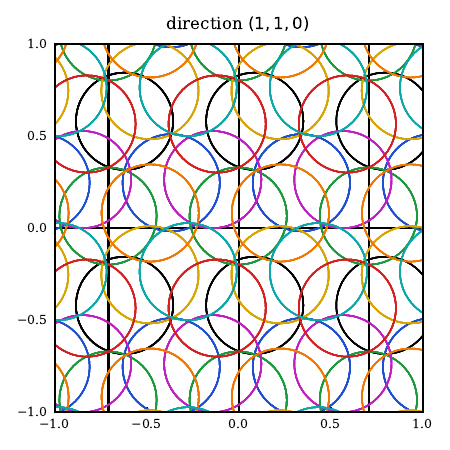}
\includegraphics[width=0.32\textwidth]{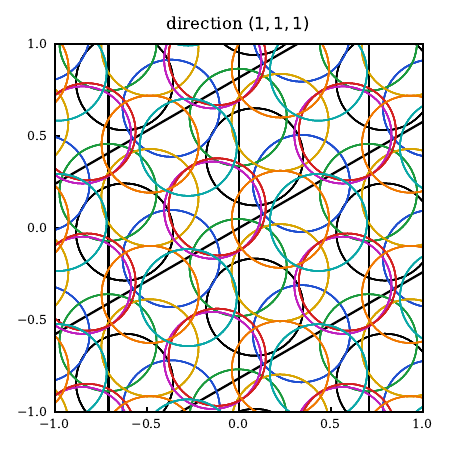}
\caption{The eight equal balls of Theorem~\ref{thm:eight}, as in Figure~\ref{fig:seven}, one colour per ball in the order of Table~\ref{tab:eight} (row by row): black, blue, green, yellow, magenta, red, orange, teal.}\label{fig:eight}
\end{figure}

\begin{figure}[t]\centering
\includegraphics[width=\textwidth]{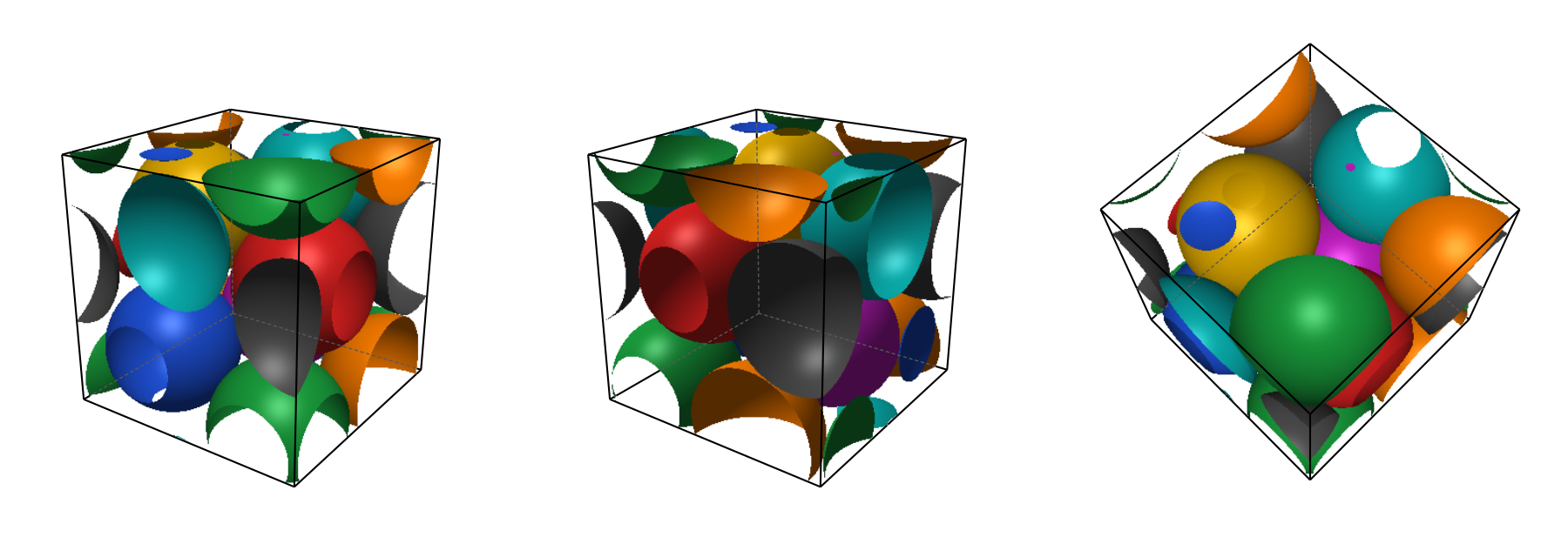}
\caption{The eight equal balls of Theorem~\ref{thm:eight}, clipped to the unit cube, from three angles; colours as in Figure~\ref{fig:eight}, except that the first ball is dark grey.}\label{fig:eight3d}
\end{figure}

\begin{figure}[t]\centering
\includegraphics[width=0.32\textwidth]{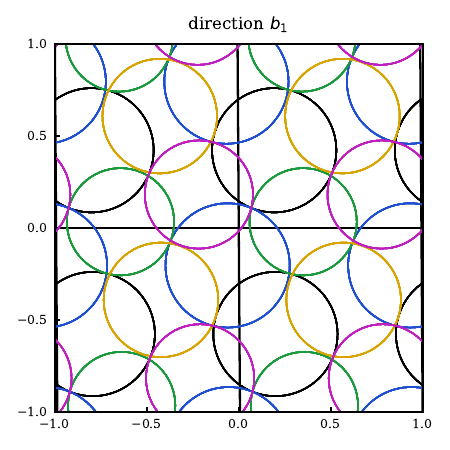}
\includegraphics[width=0.32\textwidth]{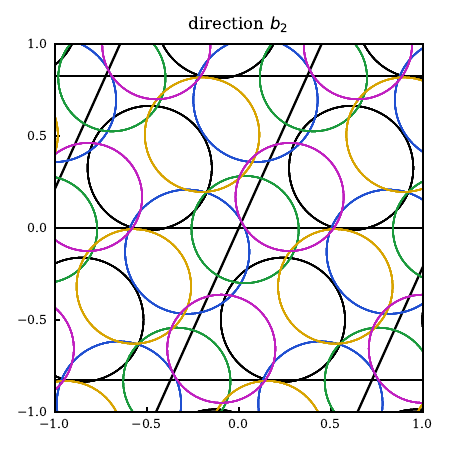}
\includegraphics[width=0.32\textwidth]{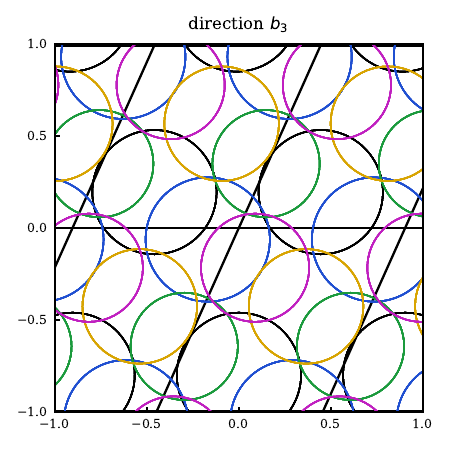}
\caption{The five balls of Theorem~\ref{thm:five} on $\R^3/\Lambda_5$, projected along the basis vectors $b_1$,
$b_2$, $b_3$ of $\Lambda_5$, one colour per ball in the order of Table~\ref{tab:five}: black, blue, green, yellow,
magenta.}\label{fig:five}
\end{figure}

\begin{figure}[t]\centering
\includegraphics[width=\textwidth]{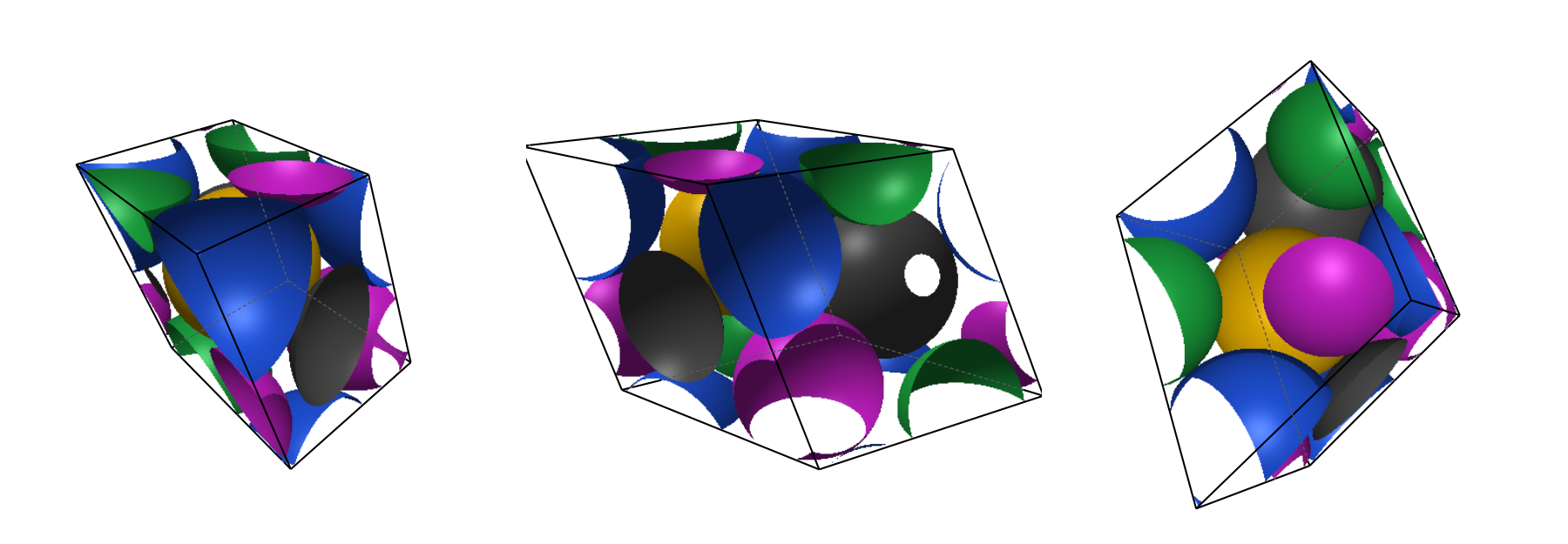}
\caption{The five balls of Theorem~\ref{thm:five} and their $\Lambda_5$-translates, clipped to the cell
$B[0,1]^3$ of $\Lambda_5$, from three angles; colours as in Figure~\ref{fig:five}, except that the first ball is dark
grey.}\label{fig:five3d}
\end{figure}

\begin{figure}[t]\centering
\includegraphics[width=0.32\textwidth]{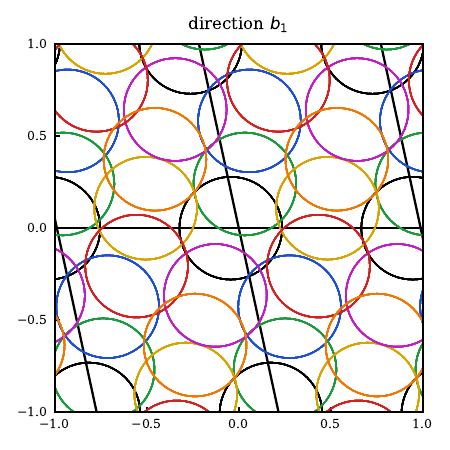}
\includegraphics[width=0.32\textwidth]{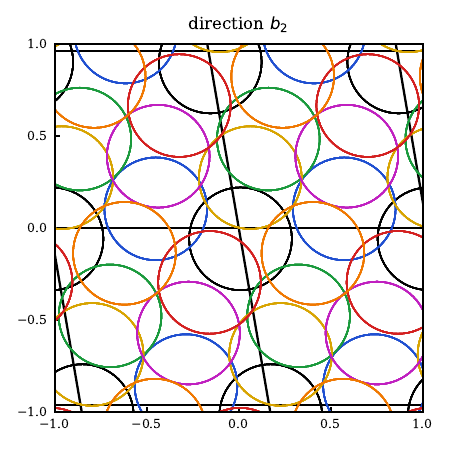}
\includegraphics[width=0.32\textwidth]{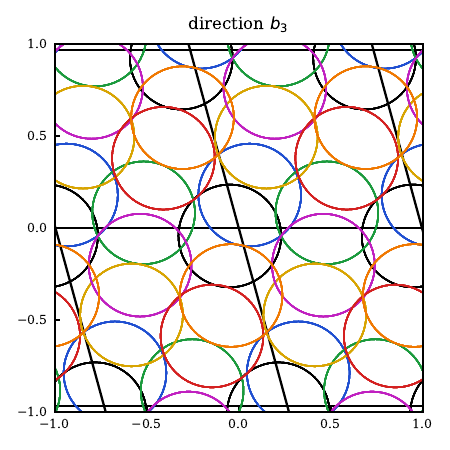}
\caption{The seven equal balls of Theorem~\ref{thm:seveneq} on $\R^3/\Lambda_7$, projected along $b_1$, $b_2$,
$b_3$, one colour per ball in the order of Table~\ref{tab:seveneq} (row by row): black, blue, green, yellow,
magenta, red, orange.}\label{fig:seveneq}
\end{figure}

\begin{figure}[t]\centering
\includegraphics[width=\textwidth]{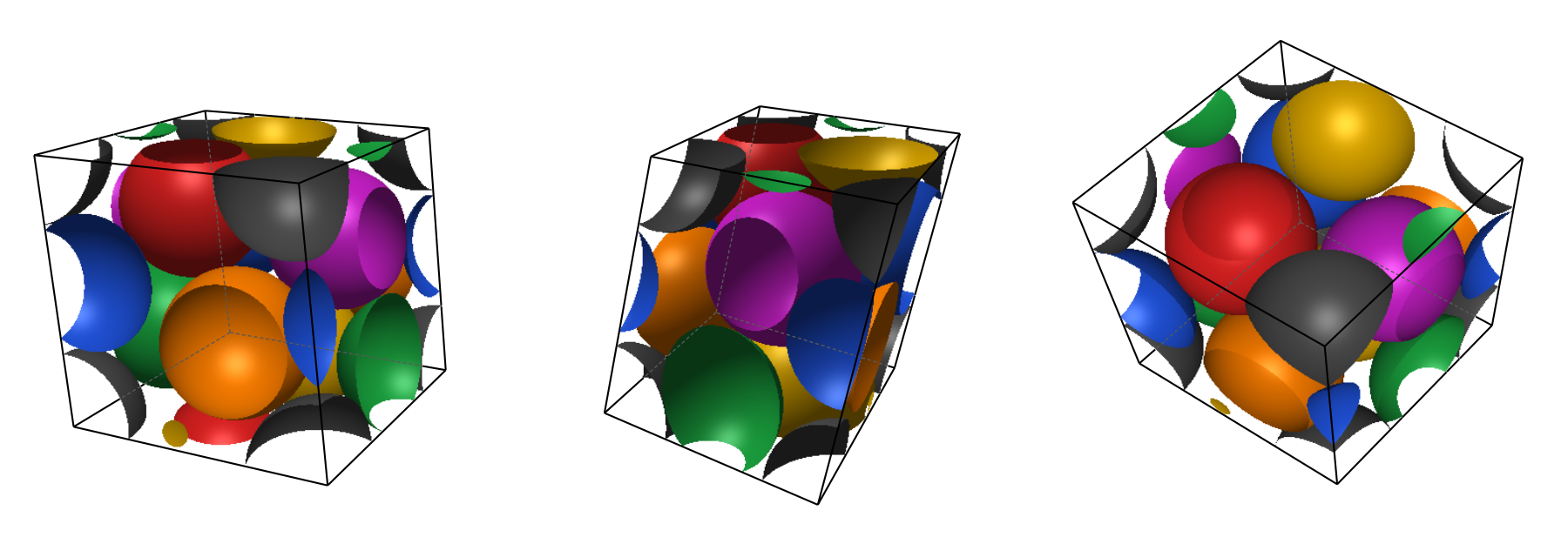}
\caption{The seven equal balls of Theorem~\ref{thm:seveneq} and their $\Lambda_7$-translates, clipped to the cell
$B[0,1]^3$ of $\Lambda_7$, from three angles; colours as in Figure~\ref{fig:seveneq}, except that the first ball is
dark grey.}\label{fig:seveneq3d}
\end{figure}

Figures~\ref{fig:seven}--\ref{fig:seveneq3d} show the four configurations. As in Section~2, we use projections
in some directions $p$ for plotting.
Projecting along $p$ onto $p^\perp$ turns every ball into a disk of the same radius.
All lines of direction $p$ are blocked if and only if the projected scatterers
cover the plane.

To draw $p^\perp$ we fix two orthonormal vectors in it and use them as coordinate axes. (These differ from the
axes of the figures of Section~2.) The point $(x,y,z)$ is drawn at
\begin{center}
\begin{tabular}{ll}
$(x,\ y)$ & for $p=(0,0,1)$, axes $(1,0,0)$, $(0,1,0)$;\\
$\big((x-y)/\sqrt2,\ z\big)$ & for $p=(1,1,0)$, axes $(1,-1,0)/\sqrt2$, $(0,0,1)$;\\
$\big((x-y)/\sqrt2,\ (x+y-2z)/\sqrt6\big)$ & for $p=(1,1,1)$, axes $(1,-1,0)/\sqrt2$, $(1,1,-2)/\sqrt6$.
\end{tabular}
\end{center}
Since $p$ is an integer vector, the
projection of $\Z^3$ onto $p^\perp$ is a two-dimensional lattice, and the picture is periodic with respect to it. The
thick lines pass through the points of this projected lattice and cut the plane into fundamental cells of area
$1/|p|$ (a cell of $\Z^3$ has volume $1$, and the lattice points on a line of direction $p$ are $|p|$ apart): unit squares for $p=(0,0,1)$, rectangles of size $1/\sqrt2\times1$ for $p=(1,1,0)$, and cells of the
hexagonal lattice with minimal distance $\sqrt{2/3}$ for $p=(1,1,1)$. By periodicity it suffices to check that
one cell is covered.

For the configurations on $\R^3/\Lambda$ we project along the three basis vectors $b_k$, with $B$ the upper
triangular matrix with $B^{\mathsf T}B=G$ (so $b_1$ is a multiple of $(1,0,0)$). The plane $b_k^\perp$ is drawn
with orthonormal axes, the first one along the component of $b_{k+1}$ (indices modulo $3$) orthogonal to $b_k$; the
thick lines pass through the projected lattice $\pi_{b_k}(\Lambda)$, whose cells have area $\det\Lambda/|b_k|$.
The three-dimensional pictures show the balls and their $\Lambda$-translates clipped to the cell $B[0,1]^3$ of
$\Lambda$, a parallelepiped, instead of the unit cube.

\FloatBarrier
\subsection{Shortest free flights}\label{sec:gaps}

As at the end of Section~2, we record the shortest free flight.
For the example with eight equal balls it is $\tau\approx2.03\cdot10^{-3}$, attained by the third and
the eighth ball of Table~\ref{tab:eight}, counted row by row (the latter translated by $(1,0,-1)$). With $R=33/125$, formula~\eqref{eq:lambda} gives the one-step expansion $\lambda\approx1.132$ along the $2$-periodic orbit between these two balls,
so $\lambda^{n_0}>16$ requires $n_0\ge23$, against $n_0\ge36$ for the first construction. For the seven balls the
smallest gap is about $1.5\cdot10^{-4}$, between a ball of orbit $A$ and one of orbit $B$; this is even shorter
than in Section~2. Our searches minimised the number of scatterers and made no attempt to make the shortest free flight
longer, so this is not surprising.

\subsection{Category A billiard tables in dimension 4}\label{sec:d4}

We give the first known explicit example of a category A billiard table in dimension 4. Let
$h=(\tfrac12,\tfrac12,\tfrac12,\tfrac12)$, and let $D_4^*=\Z^4\cup(\Z^4+h)$, the dual of the lattice
$D_4=\{x\in\Z^4:x_1+\dots+x_4\text{ even}\}$ (that is, the set of $y\in\R^4$ with $\langle x,y\rangle\in\Z$ for
all $x\in D_4$).

\begin{theorem}[dimension four]\label{thm:d4}
The $774$ balls listed in the file \texttt{d4-774-balls.txt} of \cite{repo} form a category A billiard table on~$\T^4$.
\end{theorem}

\begin{corollary}[dimension four, lattice torus]\label{cor:d4star}
The $387$ balls listed in the file \texttt{d4-387-balls.txt} of \cite{repo} form a category A billiard table on
$\R^4/D_4^*$.
\end{corollary}

\begin{proof}
The $774$ balls of Theorem~\ref{thm:d4} are the $387$ balls of the corollary together with their translates by $h$,
reduced modulo $\Z^4$. Since $D_4^*=\Z^4\cup(\Z^4+h)$, the $\Z^4$-translates of the $774$ balls are exactly the
$D_4^*$-translates of the $387$ balls, so the corollary and the theorem are statements about the same family of
balls in $\R^4$.
\end{proof}

All centres lie in $10^{-6}\Z^4$ and all radii in $10^{-6}\Z$; the radii range from $0.008565$ to $0.499915$. Two large
balls of radius $0.499915$ are centred at $0$ and $h$, that is, on $D_4^*$, so they almost touch. Two balls of radius
$0.20642$ sit close to the ``deep holes'' $(\tfrac12,\tfrac12,0,0)$ and $(0,0,\tfrac12,\tfrac12)$ of $D_4^*$, $46$
balls have radii between $0.1$ and $0.134$, and the remaining $724$ balls have radii below $0.1$. The two large balls
and the $50$ balls of radius at least $0.1$ form the \emph{skeleton}. It already blocks every line whose direction
is not one of $87$ integer directions $p$, all with $|p|^2\le20$: up to the order and the signs of the coordinates,
these are $(0,0,0,1)$ ($4$ directions), $(0,0,1,1)$ ($12$), $(0,1,1,1)$ ($16$), $(1,1,1,1)$ ($8$), $(0,0,1,2)$ ($4$),
$(1,1,1,3)$ ($32$) and $(1,1,3,3)$ ($11$). The other $722$ balls block the remaining lines
of these $87$ directions.

\begin{figure}[t]\centering
\includegraphics[width=\textwidth]{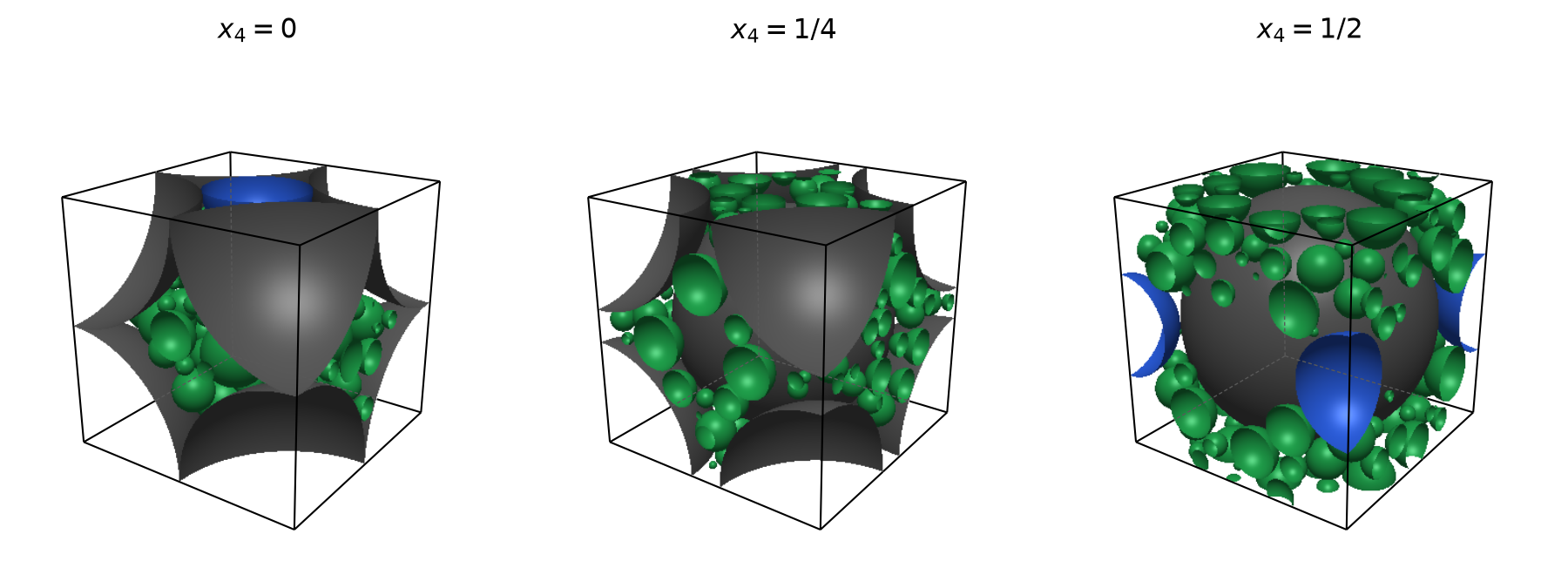}
\caption{The configuration of Theorem~\ref{thm:d4} cut by the coordinate hyperplanes $x_4=0,\ \tfrac14,\ \tfrac12$: each
ball meets $\{x_4=c\}$ in a three-dimensional ball, shown with its $\Z^3$-translates clipped to the unit cube.
Only the balls that meet the hyperplane are shown. Grey: the two large balls; blue: the two balls of radius $0.206$;
green: the other balls. For $x_4=0,\ \tfrac14,\ \tfrac12$ these are $1$, $2$, $1$ of the $2$ large balls, $1$, $0$, $1$
of the $2$ balls of radius $0.206$ and $95$, $80$, $95$ of the other $770$ balls.}\label{fig:d43d}
\end{figure}

\begin{figure}[t]\centering
\includegraphics[width=\textwidth]{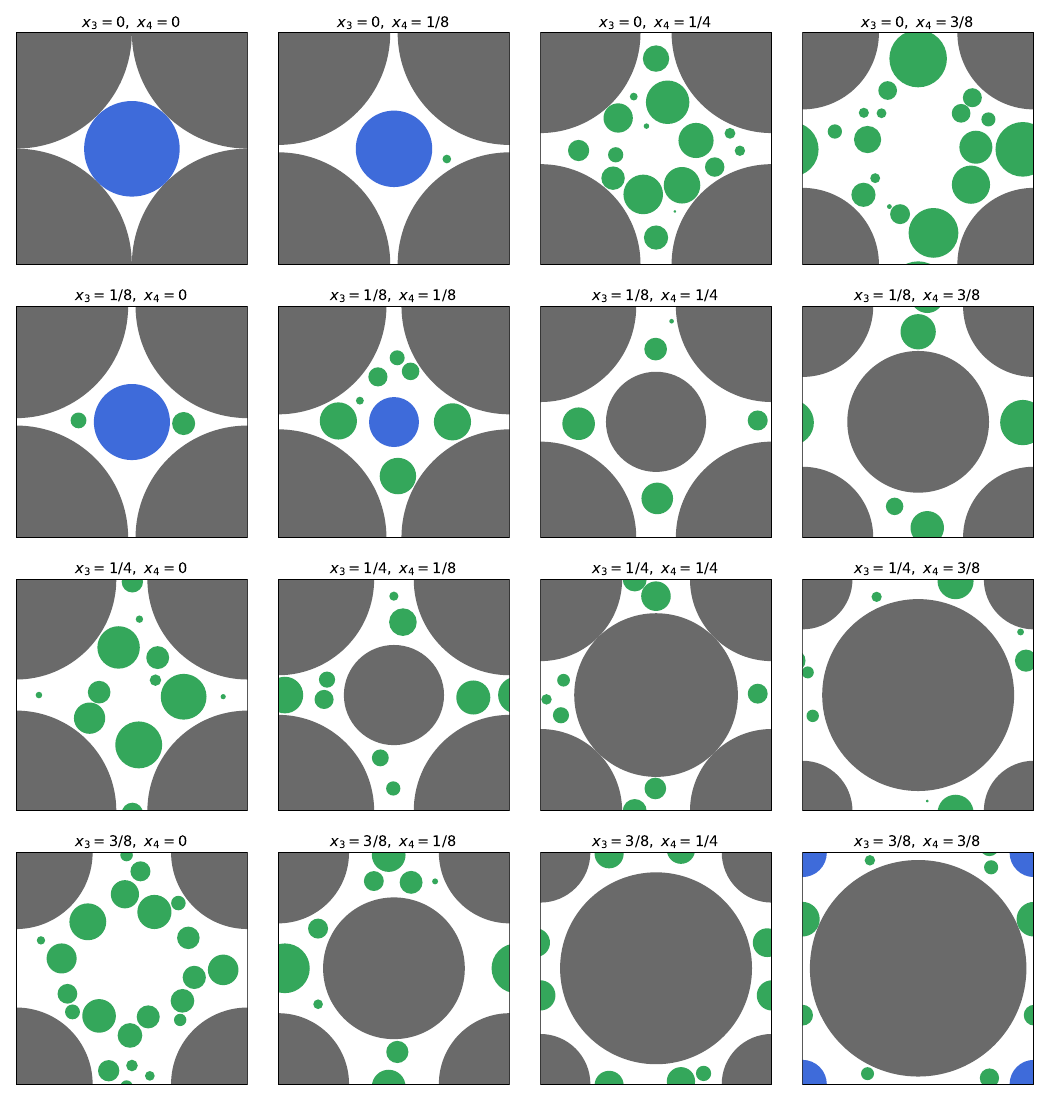}
\caption{The configuration of Theorem~\ref{thm:d4} cut by the coordinate planes $\{x_3=a,\ x_4=b\}$,
$a,b\in\{0,\tfrac18,\tfrac14,\tfrac38\}$ (rows: $a$; columns: $b$), in the unit square of the $(x_1,x_2)$-plane.
Colours as in Figure~\ref{fig:d43d}.}\label{fig:d42d}
\end{figure}

We note that intersections of the 4 dimensional example with 3 and 2 dimensional affine coordinate subspaces,
such as $\{x_4=c\}$ or $\{x_3=a,\ x_4=b\}$, generate infinitely many examples of category A configurations with
spherical scatterers on $\T^3$ and $\T^2$. Indeed, the sections of the closed balls are disjoint, and every line in such a
subspace is a line in $\R^4$, so it meets one of the open balls at a point of the subspace. If a subspace only
touches a ball, the section is a single point. It is not needed for blocking, since the open ball does not meet the
subspace, so we simply leave it out; no subspace has to be excluded.
Some
intersections with coordinate subspaces are depicted in Figures~\ref{fig:d43d} and~\ref{fig:d42d}. The
three-dimensional sections have many more balls than the examples above: every section $\{x_k=c\}$ meets at least
$62$ of the balls, against $7$ in Theorem~\ref{thm:seven}.

\FloatBarrier
\subsection{Lower bounds}\label{sec:lower}

\begin{theorem}[how few scatterers]\label{thm:lower}\leavevmode
\begin{enumerate}
\item[(a)] Every category A billiard table of balls on $\T^3$ has at least $4$ balls.
\item[(b)] Every category A billiard table of balls of a common radius on $\T^3$ has at least $5$ balls.
\item[(c)] On $\T^2$ one disk never suffices, and two equal disks do: the disks of radius $8/25$ centred at
$(0,0)$ and $(\tfrac12,\tfrac25)$ form a category A billiard table. So the minimum on $\T^2$ is $2$, for equal and for unequal radii.
\end{enumerate}
\end{theorem}

In Theorem~\ref{thm:lower} the centres and radii are arbitrary real numbers.

\emph{Sketch of proof of (a) and (b)} (computer-assisted, fully checked in Lean). 
It suffices to show that at most $3$ balls of arbitrary radii, and at most $4$ balls of a common radius,
always leave a free line. We prove slightly more, and this is what the Lean statements say: even if the balls are
allowed to touch, there is a line that misses all the open balls, that is, stays at distance at least $r_i$ from
every centre of a ball of radius $r_i$. By Definition~\ref{def:catA} such a line is a free flight.

After normalisation the configurations lie in a box in a $9$-dimensional parameter space; the parts of the box
that violate the normalisation are removed by the first test below.
For (a) the largest ball is centred at $0$, the second centre $c_1$ is reduced modulo $\Z^3$ and by the $48$ symmetries of the
cube to $0\le c_{1x}\le c_{1y}\le c_{1z}\le\tfrac12$, the third centre $c_2$ is reduced modulo $\Z^3$, and the radii
are ordered; the parameters are the centres $c_1,c_2$ and the three radii. For (b) a closest pair modulo $\Z^3$ is
moved to $(0,c_1)$ with $c_1$ as before, and $c_2,c_3$ are reduced modulo $\Z^3$ and ordered by their first coordinates; the parameters are the centres
$c_1,c_2,c_3$. The common radius $r$ need not be searched over: since $(0,c_1)$ is a closest pair, disjointness
forces $r\le|c_1|/2$, so it suffices to find a line at distance at least $|c_1|/2$ from every centre. Such a line
misses every ball of radius $r$, whatever the admissible value of $r$.

This box is too large to be handled by a single test, so it is cut into pieces. A \emph{bisection tree} is the
record of this cutting: a box is split at the midpoint of one of its coordinates into two halves, each half is
either split again or accepted, and the accepted boxes, the \emph{leaves}, cover the original box. A box is accepted
when one of three simple tests succeeds for every configuration in it: the box violates the normalisation; or it
contradicts disjointness, which for (a) means that two balls are forced to overlap and for (b) that two translated
centres are forced to be closer than $|c_1|$, so that $(0,c_1)$ would not be a closest pair; or a single line
$q+tp$, with $q$ and $p$ fixed, is free for every configuration in the box. Since the leaves cover the whole box, every admissible configuration has a free line.

The third test rests on an explicit formula. By the Lagrange identity, the distance from a point $x$ to the line
$q+tp$ is $|(q-x)\times p|/|p|$. Thus the line misses the open ball $B(x,\rho)$ if and only if
$|(q-x)\times p|\ge\rho|p|$. For the translates $x=c+n$ we have $(q-c-n)\times p=w-n\times p$ with $w=(q-c)\times p$,
and $n\times p$ is an integer vector. Hence the line misses all translates of $B(c,\rho)$ as soon as
$\sum_{j=1}^3\operatorname{dist}(w_j,\Z)^2\ge\rho^2|p|^2$, where $w_1,w_2,w_3$ are the coordinates of $w$; the left-hand
side is the squared distance from $w$ to the nearest integer vector. On a box, each $w_j$ ranges over an interval, which gives a lower
bound for $\operatorname{dist}(w_j,\Z)$ valid for every configuration in the box; together with an upper bound for
$\rho$ over the box (for (b), $\rho=|c_1|/2$), the inequality is checked in integer arithmetic. The certificates have $725\,929$ leaves for (a) and $943\,773$ for (b); their
hardest regions surround the touching body-centred pair and the face-centred cubic configuration, respectively.

\emph{Proof of (c)} (Complete). One disk is never enough, by Remark~\ref{rem:oneball} with $d=2$.

Now let $r=\tfrac8{25}$, and take the disks of radius $r$ centred at $(0,0)$ and $(\tfrac12,\tfrac25)$. Let $q+tv$ be a
line. For a point $w$ put $s(w)=w_1v_2-w_2v_1$. Then the distance from $w$ to the line is $|s(q)-s(w)|/|v|$. For an
integer vector $n$, the value $s(n)=n_1v_2-n_2v_1$ runs through the additive group $G$ generated by $v_1$ and $v_2$.
There are two cases.

If $v_1$ and $v_2$ are linearly independent over $\mathbb Q$, the group $G$ is dense in $\R$. So some $s(n)$ is
within $r|v|$ of $s(q)$, and the disk centred at $n$ meets the line. This is the case of an irrational direction.

Otherwise the direction is rational: $v$ is a positive multiple of an integer vector, that is, $v=\kappa\,(a_1,a_2)$
with a real number $\kappa>0$ and coprime integers $a_1,a_2$. Then $s(n)=\kappa\,(n_1a_2-n_2a_1)$, and since $a_1,a_2$ are coprime,
these values are exactly the multiples of $\kappa$, so $G=\kappa\Z$. Hence we can choose $n\in\Z^2$ with $|s(q)-s(n)|\le \kappa/2$. The translate of the disk at the origin by $n$ is
centred at $n$, and the distance of $n$ from the line is at most $\frac{\kappa/2}{|v|}=\frac1{2\sqrt{a_1^2+a_2^2}}$. If $a_1^2+a_2^2\ge3$, this is at most
$\frac1{2\sqrt3}<r$, so the disk at the origin and its translates already block every line of this direction.

This leaves the directions with $|a_1|,|a_2|\le1$, that is, $(1,0)$, $(0,1)$ and $(1,\pm1)$ up to sign. For these the
second disk is needed, and we check them by hand. For $(1,0)$ the two disks cover the heights
$(-\tfrac8{25},\tfrac8{25})$ and $(\tfrac2{25},\tfrac{18}{25})$ modulo $1$, which together cover all heights. The direction
$(0,1)$ is similar. The worst case is $(1,\pm1)$: there every line is at distance at most $\tfrac9{20}/\sqrt2$ from a
centre, and $\tfrac9{20}<\tfrac8{25}\sqrt2$.

The disjointness follows from the elementary computation $|(\tfrac12,\tfrac25)+n|^2\ge\tfrac{41}{100}>(\tfrac{16}{25})^2$
for $n\in\Z^2$, together with $2r=\tfrac{16}{25}<1$ for the translates of each disk. \qed

Theorem~\ref{thm:lower} and \cite{H} give the lower bounds $4$, $5$, $2$ and $2$ for (Q1)--(Q4) in dimension $3$,
against the upper bounds $7$, $8$, $5$ and $7$ of Theorems~\ref{thm:seven}, \ref{thm:eight}, \ref{thm:five}
and~\ref{thm:seveneq}.

\begin{remark}\label{rem:hex}
On a general lattice torus one disk does suffice in dimension $2$. Let $\Lambda$ be the hexagonal lattice spanned by
$(1,0)$ and $(\tfrac12,\tfrac{\sqrt3}2)$, so $\det\Lambda=\tfrac{\sqrt3}2$, and take one disk of radius $r$ with
$\tfrac{\sqrt3}4<r<\tfrac12$. Its $\Lambda$-translates are disjoint since $2r<1$. A line whose direction is not
that of a lattice vector comes arbitrarily close to lattice points. For a primitive $p\in\Lambda$, the lattice
projects onto $p^\perp$ to a one-dimensional lattice of spacing $\det\Lambda/|p|\le\tfrac{\sqrt3}2<2r$, so every line
of direction $p$ passes within distance $\tfrac{\sqrt3}4<r$ of a lattice point. Hence the answer to (Q3) and (Q4) for $d=2$
is $1$, while on $\T^2$ it is $2$.
\end{remark}

\subsection{The proofs}\label{sec:proofs}

This subsection describes the proofs of Theorems~\ref{thm:seven}, \ref{thm:eight}, \ref{thm:five},
\ref{thm:seveneq} and~\ref{thm:d4} (Corollary~\ref{cor:d4star} was derived from Theorem~\ref{thm:d4} above).
Explicit quantitative bounds handle all but finitely many directions, and they determine exactly which finite data
a computer has to check: the remaining directions and the disjointness of the balls, in exact arithmetic. The
complete proofs are the Lean proofs of Section~\ref{sec:lean}. We describe the case of $\T^3$ first, then the
changes for a general lattice torus $\R^3/\Lambda$, and the case of $\T^4$ at the end.

\paragraph{No corner points.} All radii are below $\tfrac12$, so two balls with centres in the unit cube can meet only
if one of them is translated by a vector $n\in\{-1,0,1\}^3$. This leaves finitely many pairs, and for each of them
we check that the distance of the centres exceeds the sum of the radii, in exact rational arithmetic.

\paragraph{Finite horizon: reduction to finitely many directions.} There are infinitely many directions, and the
point of the argument is that all but finitely many of them are blocked for a simple reason. The case split rests
on Kronecker's theorem \cite[Thm.~444]{HW}, in the following form: a line is dense, modulo $\Z^d$, in a translate
of the lattice subspace orthogonal to its integer normals (in $\T^d$ itself if it has none). In particular every free subspace is a lattice subspace;
in the billiard literature this is used, e.g., in \cite[Sec.~4]{D12} and \cite[Claim~1]{NSzV}. The point of the
argument below is to make this effective: to reduce finite horizon to explicitly finitely many checks.

In (ii) and (iii) below it is convenient to have a single radius, so there all balls are shrunk to the smallest
radius $r_*$. Shrinking a ball can only make blocking harder, so whatever the shrunk balls block, the configuration
blocks. For Theorem~\ref{thm:seven}, $r_*=1017/5000$, and for Theorem~\ref{thm:eight}, $r_*=33/125$ is the common
radius. All balls, with their actual radii, are used again in the certificates for the finitely many directions
that remain.

We also use precomputed \emph{covering lists}. Let $D$ be the common denominator of the centre coordinates, and let $N$ be the largest
integer below $7/(12r_*^2)$, that is, $N=14$ and $8$ for Theorems~\ref{thm:seven} and~\ref{thm:eight}; this is
the threshold of the first case of (iii) below. For each primitive integer vector $m$ with
$|m|^2\le N$, our program computes a list consisting of an integer $d_{\max}\ge0$ and, for each $j=0,\dots,D-1$, a
ball with centre $c$ and a vector $n\in\Z^3$ such that $\langle c+n,m\rangle$ is within $d_{\max}/D$ of $j/D$; Lean
checks every entry. Then every real number is within $\alpha_m=(2d_{\max}+1)/(2D)$ of some $\langle c+n,m\rangle$,
and Lean also checks that $\alpha_m<r_*|m|$, a single inequality in integers.

Let $v$ be the direction of a line, and consider the integer vectors orthogonal to $v$.
\begin{enumerate}[label=(\roman*)]
\item \emph{No nonzero integer vector is orthogonal to $v$.} Then the line is dense in $\T^3$ (Kronecker's
theorem), so it meets every ball.
\item \emph{The integer vectors orthogonal to $v$ are exactly the multiples $km$, $k\in\Z$, of one primitive
integer vector $m$.} Fix such a $v$ and a line $\{q+tv:t\in\R\}$, and put $s=\langle q,m\rangle$. The line lies in
the plane $H_s=\{x\in\R^3:\langle x,m\rangle=s\}$, and by Kronecker's theorem its image in $\T^3$ is dense in the
image of $H_s$. Since the balls are open, the line therefore meets a ball if and only if the plane $H_s$ does. The
plane $H_s$ meets the ball $B(c+n,r)$ if and only if $|\langle c+n,m\rangle-s|<r|m|$. Hence every line of
direction $v$ is blocked if and only if, for every $s\in\R$, there are a ball $B(c,r)$ of the configuration and a
vector $n\in\Z^3$ with $|\langle c,m\rangle+\langle n,m\rangle-s|<r|m|$.
This condition depends only on $m$, not on $v$, so it settles all directions $v$ of this kind with the same $m$ at
once. Because $m$ is primitive, $\langle n,m\rangle$ takes every integer value as $n$ runs through $\Z^3$, so the
condition says that the intervals of length $2r|m|$ centred at the numbers $\langle c,m\rangle$, one for each ball,
cover $\R/\Z$. With the common radius $r_*$, if $|m|>1/(2r_*)$ one interval alone has length greater than $1$,
and the condition holds. The other $m$ satisfy $|m|^2\le6$ and $3$, respectively, so $|m|^2\le N$, and the
covering list for $m$ gives the covering: every real number is within $\alpha_m<r_*|m|$ of a centre of an interval of
length $2r_*|m|$.
\item \emph{$v$ is a multiple of a primitive integer vector $p$.} Then the line is closed in $\T^3$. Let
$\pi_p$ be the orthogonal projection onto the plane $p^\perp$. A line of direction $p$ projects to a single point,
and it meets the ball $B(c+n,r)$ if and only if that point lies in the disk of radius $r$ centred at $\pi_p(c+n)$.
So all lines of direction $p$ are blocked if and only if these projected disks cover $p^\perp$. As in
Section~\ref{sec:d3}, the picture is periodic under the lattice $\pi_p(\Z^3)$, whose cells have area $1/|p|$, so it
suffices to cover one cell. For all but finitely many $p$ the disks cover $p^\perp$ for one of two simple
reasons. Let $A$ be the squared length of a shortest nonzero integer vector orthogonal to $p$.
The idea is the following. The cells of $\pi_p(\Z^3)$ have area $1/|p|$, so for long $p$ the projected lattice is
dense on average. It may still leave large holes: it lies on parallel lines $1/\sqrt A$ apart, with its points close
together along each line. If $A$ is large, these lines are close to each other, and a single ball with its
translates covers $p^\perp$ (first case). If $A$ is small, the lines can be far apart, but then $p$ is orthogonal to
one of the finitely many short vectors $m$; the covering list for $m$, which uses all the balls, shrunk to radius $r_*$, covers the
direction across the lines, and the points along each line cover the other direction once $|p|$ is large enough
(second case). Only the finitely many $p$ that are orthogonal to a short $m$ and are not long enough remain.
  \begin{itemize}
  \item \emph{First case: $A>N$, no short integer vector orthogonal to $p$.} Let $m$ be an integer vector orthogonal to $p$ with $|m|^2=A$; it
  lies in $p^\perp$. For $x\in\Z^3$, $\langle\pi_p x,m\rangle=\langle x,m\rangle$ is an integer, and every integer
  occurs. So the projected lattice $\pi_p(\Z^3)$ lies on the parallel lines $\{y:\langle y,m\rangle=k\}$, $k\in\Z$,
  which are $1/\sqrt A$ apart. A cell of $\pi_p(\Z^3)$ has area $1/|p|$, so on each of these lines the lattice
  points are $\sqrt A/|p|$ apart. Hence every point of $p^\perp$ is within $1/(2\sqrt A)$ of one of the lines, and
  along that line within $\sqrt A/(2|p|)$ of a lattice point. By Pythagoras,
  \begin{equation}\label{eq:babai}
  \operatorname{dist}\bigl(x,\pi_p(\Z^3)\bigr)^2\le\Bigl(\frac1{2\sqrt A}\Bigr)^2+\Bigl(\frac{\sqrt A}{2|p|}\Bigr)^2
  =\frac14\Bigl(\frac1A+\frac A{|p|^2}\Bigr)\qquad\text{for every }x\in p^\perp;
  \end{equation}
  this is the nearest plane method of Babai \cite{Babai}. The integer
  vectors orthogonal to $p$ form a two-dimensional lattice whose cells have area $|p|$, and $m$ is a shortest vector
  in it. Since the Hermite constant in dimension two is $2/\sqrt3$ \cite[Sect.~1.5.1]{Ng}, $A\le\tfrac2{\sqrt3}|p|$,
  that is, $A^2\le\tfrac43|p|^2$, or $A/|p|^2\le 4/(3A)$. Inserting this into \eqref{eq:babai} gives
  $\operatorname{dist}(x,\pi_p(\Z^3))^2\le\frac7{12A}$, which is below $r_*^2$ exactly when $A>7/(12r_*^2)$. Hence for $A>N$ any
  single ball and its translates block every line of direction $p$, whatever $|p|$ is.
  \item \emph{Second case: $A\le N$, and $|p|$ large enough.} Then $p$ is orthogonal to a primitive $m$ with $|m|^2\le N$, so there is a
  covering list for $m$, and with it the number $\alpha_m$. The projected lattice is thin in the direction of $m$, so the
  first bound may fail; instead we use the configuration itself. In the direction of $m$, the covering list gives, for a point $x$ of $p^\perp$, a ball whose
  projected centre is at distance $a\le\alpha_m/|m|<r_*$ from $x$. Along the orthogonal direction $p\times m$, the
  translates of that ball are spaced $|m|/|p|$ apart, so the nearest of them is at distance $b\le|m|/(2|p|)$ from $x$
  in that direction. The two directions are orthogonal, so $x$ is at distance $\sqrt{a^2+b^2}$ from that projected
  centre, and this is less than $r_*$ as soon as $a^2+b^2\le\alpha_m^2/|m|^2+|m|^2/(4|p|^2)<r_*^2$, that is, as soon as
  $|p|^2>C_m$, where
  \[C_m=\dfrac{|m|^2/4}{r_*^2-\alpha_m^2/|m|^2}\]
  So for each $m$ with $|m|^2\le N$ only the finitely many
  $p$ orthogonal to $m$ with $|p|^2\le C_m$ are left.
  \end{itemize}
So the directions left over form the finite set $\mathcal P$ of primitive $p$ orthogonal to some primitive $m$ with
$|m|^2\le N$ and $|p|^2\le C_m$. They are certified one by one, and Lean checks that the list of
certified directions contains all of them. There are $805$ of them for Theorem~\ref{thm:seven} and $109$ for
Theorem~\ref{thm:eight} (see the table below); the lists are part of the Lean development in \cite{repo}.
\end{enumerate}

\begin{figure}[t]\centering
\includegraphics[width=0.49\textwidth]{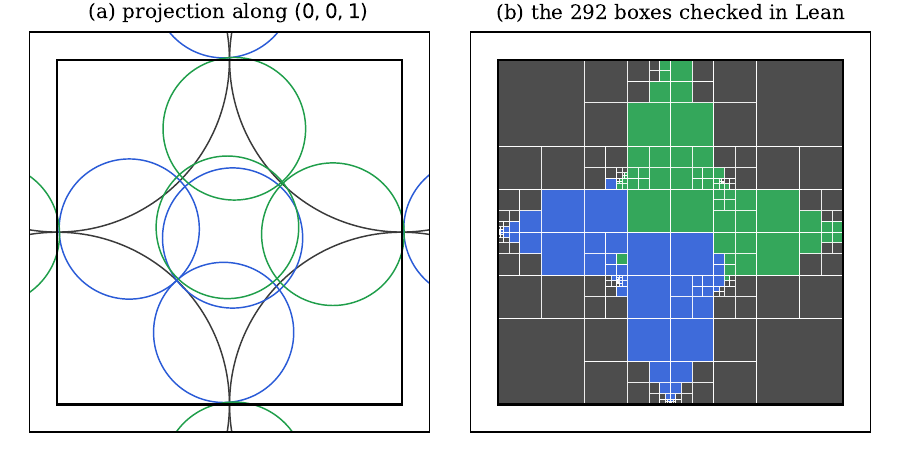}\hfill\includegraphics[width=0.49\textwidth]{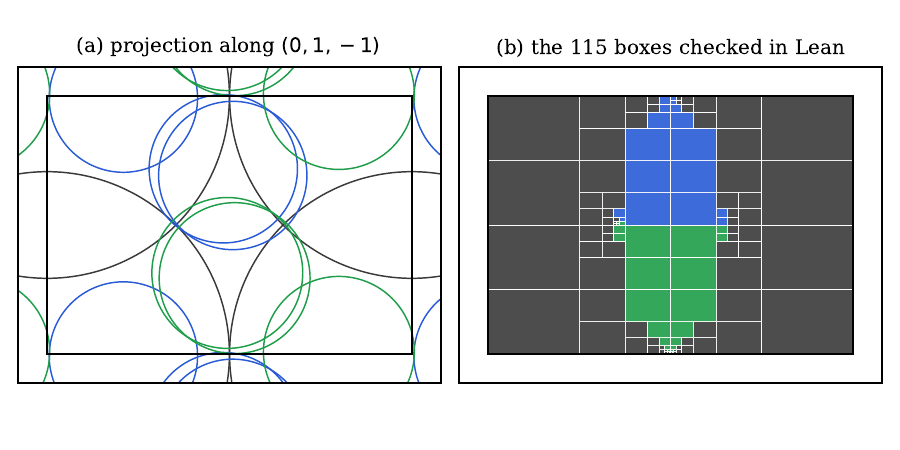}
\caption{Part of the certificate for Theorem~\ref{thm:seven}: for $p=(0,0,1)$ (left pair) and $p=(0,1,-1)$ (right pair), (a) the projected disks over a fundamental cell of $p^\perp/\pi_p(\Z^3)$ and (b) the boxes of the quadtree checked in Lean, each coloured by the orbit of the ball whose disk contains it.}\label{fig:sevencert}
\end{figure}

\begin{figure}[t]\centering
\includegraphics[width=0.49\textwidth]{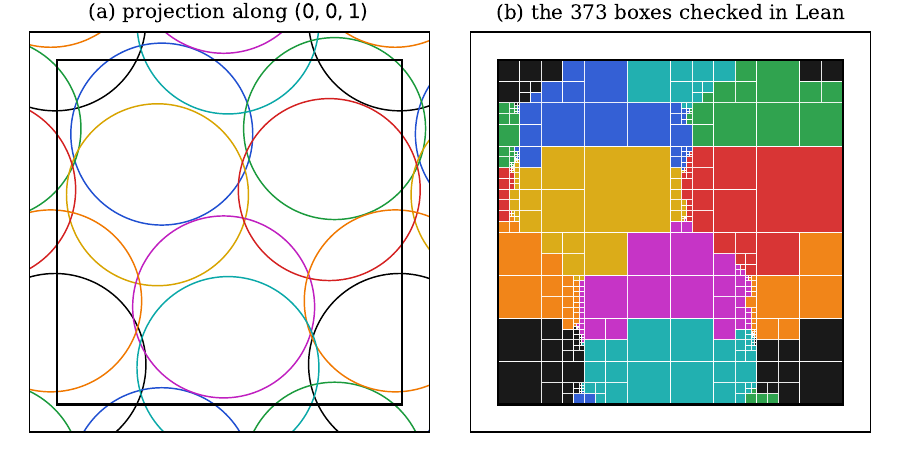}\hfill\includegraphics[width=0.49\textwidth]{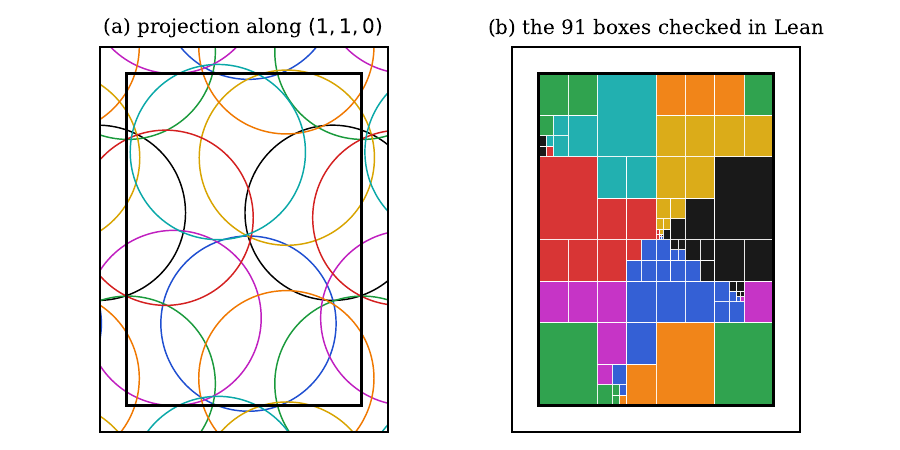}
\caption{Part of the certificate for Theorem~\ref{thm:eight}, as in Figure~\ref{fig:sevencert}, for $p=(0,0,1)$ ($373$ boxes) and $p=(1,1,0)$; each box is coloured by its ball, colours as in Figure~\ref{fig:eight}.}\label{fig:eightcert}
\end{figure}

\paragraph{Certificates for the remaining directions.} For each $p\in\mathcal P$ we check directly that the
projected disks cover a cell of $p^\perp/\pi_p(\Z^3)$; this is the computer version of the pictures of
Section~2. We complete $p$ to a basis $(p,u,v)$ of $\Z^3$ and take the cell spanned by $\pi_p u$ and $\pi_p v$,
with coordinates $(x,y)\in[0,1]^2$ in this basis. The covering of the cell is recorded as a \emph{quadtree}: the
unit square is cut into four equal squares, each of these is either cut again in the same way or kept as a
\emph{leaf}, and each leaf names a disk (a ball and an integer translate) that should contain it. In the plane the
leaves are small parallelograms, called boxes below (unrelated to the boxes of parameter space in
Section~\ref{sec:lower}), and they tile the cell by construction. Since disks are
convex, a box lies inside its disk if its four corners do, and this is checked in integer arithmetic.
Figures~\ref{fig:sevencert} and~\ref{fig:eightcert} show parts of these certificates, and the table below gives
their sizes. The last column indicates how tight each configuration is. The covering margin of a direction $p$ is the largest
$\delta$ such that the disks of radii $r_i-\delta$ still cover $p^\perp$; the column gives its smallest value over
$\mathcal P$, computed in floating point, and the direction where it occurs.

\begin{center}
\begin{tabular}{lccc}\toprule
& $|\mathcal P|$ & boxes & smallest margin (float)\\\midrule
Theorem~\ref{thm:seven} & $805$ & $9\,235$ & $5.8\cdot10^{-5}$ at $p=(0,1,0)$\\
Theorem~\ref{thm:eight} & $109$ & $4\,600$ & $2.5\cdot10^{-3}$ at $p=(0,0,1)$\\
Theorem~\ref{thm:five} & $127$ & $4\,477$ & $9.8\cdot10^{-6}$ at $p=b_1$\\
Theorem~\ref{thm:seveneq} & $123$ & $3\,993$ & $2.2\cdot10^{-4}$ at $p=b_1$\\\bottomrule
\end{tabular}
\end{center}


\paragraph{A general lattice torus.} For Theorems~\ref{thm:five} and~\ref{thm:seveneq} the same argument works on
$\R^3/\Lambda$, $\Lambda=B\Z^3$, after a translation of its ingredients. The integer normals $m$ of (ii) and (iii)
are replaced by the vectors of the dual lattice $\Lambda^*=\{m:\langle x,m\rangle\in\Z\text{ for all }x\in\Lambda\}
=B^{-\mathsf T}\Z^3$; for a primitive $m\in\Lambda^*$ the values $\langle x,m\rangle$, $x\in\Lambda$, are again all
integers, so (ii) holds verbatim. The directions $p$ of (iii) are replaced by primitive lattice vectors $w\in\Lambda$.
The projected lattice $\pi_w(\Lambda)$ has cells of area $\det\Lambda/|w|$ instead of $1/|p|$, and the vectors of
$\Lambda^*$ orthogonal to $w$ form a lattice with cells of area $|w|/\det\Lambda$ instead of $|p|$. Following the
first case of (iii) with these values, the factors $\det\Lambda$ cancel: the squared distance to $\pi_w(\Lambda)$ is
at most $\tfrac14(1/A+A(\det\Lambda)^2/|w|^2)\le\tfrac7{12A}$, with the same threshold $A>7/(12r_*^2)$. In the second
case the translates along the direction orthogonal to $m$ are spaced $|m|\det\Lambda/|w|$ apart, so $C_m$ becomes $\dfrac{|m|^2(\det\Lambda)^2/4}{r_*^2-\alpha_m^2/|m|^2}$, a bound for $|w|^2$. Everything is computed exactly from the rational
Gram matrix: for $w=Bp$ and $m=B^{-\mathsf T}q$ with $p,q\in\Z^3$ we have $|w|^2=p^{\mathsf T}Gp$,
$|m|^2=q^{\mathsf T}G^{-1}q$, $(\det\Lambda)^2=\det G$, and the height of a centre $By$ along $m$ is
$\langle By,m\rangle=y\cdot q$. The certificates are the quadtrees above, with the plane metric computed from $G$
(the coordinates of a cell are the same as for $\Z^3$). For Theorem~\ref{thm:seveneq}, $r_*=279/1000$ is the common
radius. For Theorem~\ref{thm:five} we make one exception: the smallest ball, of radius $7283/25000$, is left out of
(ii) and (iii) altogether, and the other four balls are shrunk to the second smallest radius, $r_*=14693/50000$.
Leaving out a ball, like shrinking one, can only make blocking harder, and shrinking all five balls to $7283/25000$
would weaken every bound. Disjointness is checked as before, with distances
$\|B(y-y'+n)\|^2=(y-y'+n)^{\mathsf T}G(y-y'+n)$; a lower bound $\tfrac12|n|^2\le n^{\mathsf T}Gn$, valid for both
matrices, bounds the translates $n$ that need to be checked.

\paragraph{Dimension four.} The proof of Theorem~\ref{thm:d4} has the same structure; we describe the differences.
\emph{No corner points.} All radii are below $\tfrac12$, so each ball is disjoint from its own translates. For two
distinct balls we find the nearest pair of their translates coordinate by coordinate: in each coordinate, the
difference of the centres is reduced modulo $1$ to the interval $[-\tfrac12,\tfrac12]$. One inequality in integers
then shows that even this nearest pair is farther apart than the sum of the radii, so all translates of the two
balls are disjoint. This is one inequality for each of the $774\cdot773/2=299\,151$ pairs of distinct balls.

\emph{Finite horizon.} Let $k\in\{0,1,2,3\}$ be the rank of the integer vectors orthogonal to the direction
$v$ of a line.
\begin{itemize}
\item $k=0$: the line is dense in $\T^4$.
\item $k=1$, with primitive integer normal $m$: as in (ii), the condition is that intervals of length $2r|m|$
around the numbers $\langle c,m\rangle$ cover $\R/\Z$. Here the two large balls of the skeleton suffice for every
$m$, so no covering list is needed. Over all translates, their centres give the numbers $\Z$ and $\Z+\sigma/2$, where
$\sigma=m_1+m_2+m_3+m_4$. If $\sigma$ is odd, every point of $\R$ is within $\tfrac14$ of one of them; if $\sigma$ is
even, within $\tfrac12$, and then $|m|^2\equiv\sigma\equiv0\pmod 2$ gives $|m|\ge\sqrt2$. In both cases this is
less than $r|m|$ with $r=0.4999<0.499915$.
\item $k=2$: the line is dense in a translate $q+H$ of a rational plane $H$. The plane $H$ contains infinitely
many pairwise non-parallel integer directions, so it contains one, $p$, that is not among the $87$ directions of
Section~\ref{sec:d4}. By the case $k=3$, every line of direction $p$ meets a ball; in particular $q+H$ meets an
open ball, and so does the line, which is dense in $q+H$.
\item $k=3$: $v$ is a multiple of a primitive integer vector $p$. We show that every such $p$ other than the
$87$ directions of Section~\ref{sec:d4} is blocked by the skeleton alone. Recall that the large balls
are centred on $D_4^*$, the dual of $D_4$. If no nonzero vector of $D_4$ of squared norm at most $4$ is orthogonal to $p$, the two large balls
suffice. To see this, project along $p$: the centres of the large balls project onto a lattice $L$ in the
three-dimensional space $p^\perp$, and a line of direction $p$ meets a large ball as soon as its projection is within
distance $0.4999$ of $L$. The dual lattice of $L$ is $D_4\cap p^\perp$ (the dual of the projection of a lattice onto
$p^\perp$ is its dual lattice cut by $p^\perp$). Vectors of $D_4$ have even squared norm, so by assumption every
nonzero vector of this dual has squared norm at least $6$. We use the following covering bound: if $L$ is a lattice of
dimension $k$ and every nonzero vector of its dual has squared norm at least $\mu$, then every point is within squared
distance $S_k/\mu$ of $L$, where $S_0=0$ and $S_{k}=\tfrac14+\tfrac43S_{k-1}$. For $k=3$ this gives
$S_3=\tfrac{37}{36}$, so every point of $p^\perp$ is within squared distance $\tfrac{37}{36}\cdot\tfrac16<0.4999^2$ of
a projected centre. This bound takes the place of Babai's bound in (iii).

The covering bound is proved by induction on $k$, with the same Pythagoras step as in (iii). Let $w$ be a shortest
nonzero vector of the dual. The lattice $L$ lies on the parallel hyperplanes $\{x:\langle x,w\rangle=j\}$,
$j\in\Z$, which are $1/|w|$ apart, and since $w$ is shortest each of them contains points of $L$. So every point is
within squared distance $1/(4|w|^2)\le1/(4\mu)$ of one of these hyperplanes. Inside that hyperplane, the points of $L$
form a translate of a lattice of dimension $k-1$ whose dual is the projection of the dual of $L$ onto $w^\perp$.
Again because $w$ is shortest, the nonzero vectors of this projection have squared norm at least $\tfrac34\mu$, so by
induction every point of the hyperplane is within squared distance $S_{k-1}/(\tfrac34\mu)$ of $L$. The two distances
are orthogonal, and adding their squares gives $(\tfrac14+\tfrac43S_{k-1})/\mu=S_k/\mu$.

If, on the other hand, a nonzero vector $n$ of $D_4$ with $|n|^2\le4$ is orthogonal to $p$, then $p$ lies in the
hyperplane $n^\perp$. Up to sign there are $24$ such $n$, in three families: the $12$ vectors $e_i\pm e_j$ with $i<j$
(squared norm $2$); the $4$ vectors $2e_1,\dots,2e_4$ (squared norm $4$; here $n^\perp$ is the coordinate hyperplane
$\{x_i=0\}$); and the $8$ vectors $(1,\pm1,\pm1,\pm1)$, one for each choice of signs (squared norm $4$). Fix one of
them. The centres of the large balls
lie on the parallel hyperplanes $\{x:\langle x,n\rangle=s\}$, $s\in\Z$, spaced $1/|n|$ apart, so every point is within
distance $\delta_n=1/(2|n|)$ of one of them. Inside such a
hyperplane, project along $p$ as before. The centres become a lattice in a plane, whose dual consists of the
components orthogonal to $n$ of the vectors of $D_4$ orthogonal to $p$. If $\mu'$ is the smallest squared norm of a
nonzero vector of this dual, the covering bound with $k=2$ puts every point of the plane within squared distance
$S_2/\mu'=\tfrac7{12}/\mu'$ of a projected centre. By Pythagoras, $p$ is blocked if
$\delta_n^2+\tfrac7{12}/\mu'<0.4999^2$. This fails only if $p$ is orthogonal to a vector $z\in D_4$ whose component
orthogonal to $n$ is nonzero, with squared norm below $\tfrac7{12}/(0.4999^2-\delta_n^2)$, and then $p$ lies in the
plane orthogonal to both $n$ and $z$. For each $n$ there are finitely many such $z$, and for the $24$ choices of $n$
they give $122$ distinct planes. In each
of these planes one direction is certified on the skeleton with all radii slightly reduced, and, as in the second
case of (iii), Pythagoras then blocks every direction of the plane except finitely many. The directions left over
form a finite list: $7403$ directions, certified on the skeleton, and the $87$ directions, certified on the
full configuration.
\end{itemize}
The certificates are as above, one dimension higher. For a direction $p$ we complete it by integer vectors
$w_0,w_1,w_2$ to a basis of $\R^4$ and take the cell of points $s_0w_0+s_1w_1+s_2w_2$, $s\in[0,1]^3$. The cell is
covered by an \emph{octree}: the unit cube is cut into eight equal cubes, each of which is cut again or kept as a
leaf, and each leaf names a ball and an integer translate. A leaf is accepted if, at each of its eight corners, the
line of direction $p$ through the corner passes within the radius of the centre of the named ball; this condition
is convex in $s$, so the corners suffice. The octrees have about $1.8\cdot10^6$ leaves in total.

\subsection{Formal verification in Lean}\label{sec:lean}

All theorems and corollaries of this section are proved in Lean~4 with Mathlib (Theorem~\ref{thm:lower}(a),(b)
in the slightly stronger form described in Section~\ref{sec:lower}). This subsection is a guide for readers who want to check,
without knowing Lean, that the formal statements say what the theorems of the paper say. The Lean sources, the
certificates, and a script that rebuilds everything and prints each statement with its axioms are in \cite{repo}.
The Lean proof formalises
the argument of
Section~\ref{sec:proofs}, including the reduction to finitely many directions, so the theorems depend neither on
our programs nor on that description.

\paragraph{Dimension three.} Theorems~\ref{thm:seven}, \ref{thm:eight}, \ref{thm:five} and~\ref{thm:seveneq}
are proved as
\begin{center}\small
\begin{tabular}{ll}
Theorem~\ref{thm:seven} & \texttt{Horizon.Sym7.finite\_horizon\_sym7}\\
Theorem~\ref{thm:eight} & \texttt{Horizon.Eq8.finite\_horizon\_eq8}\\
Theorem~\ref{thm:five} & \texttt{Horizon.LatQ3.finite\_horizon\_lat\_q3},\\
 & \texttt{Horizon.LatQ3.exists\_finite\_horizon\_lat\_q3}\\
Theorem~\ref{thm:seveneq} & \texttt{Horizon.LatEq7.finite\_horizon\_lat\_eq7},\\
 & \texttt{Horizon.LatEq7.exists\_finite\_horizon\_lat\_eq7}
\end{tabular}
\end{center}
In Lean a ball is stored as an integer vector $C\in\Z^3$ and two integers $r_n,r_d$, and stands for the ball of
radius $r_n/r_d$ centred at $C/D$, where $D$ is a common denominator of the centre coordinates. In the statements below,
\texttt{Deq} is this $D$ ($1000$ for Theorem~\ref{thm:seven}, $2000$ for Theorem~\ref{thm:eight}) and \texttt{ballsB} is the list of
the balls of Table~\ref{tab:data}, in this format. For a positive integer \texttt{D} and a list \texttt{balls} of
triples $(C,r_n,r_d)$, the set \texttt{Config D balls} consists of all pairs (centre, radius) of the balls of the
list and their integer translates,
\[
\texttt{Config D balls}=\{(C/D+n,\ r_n/r_d): (C,r_n,r_d)\in\texttt{balls},\ n\in\Z^3\}\subset\R^3\times\R,
\]
and for $b$ in it, \texttt{b.1} is the centre and \texttt{b.2} the radius. The statement of Theorem~\ref{thm:eight} reads:
\begin{verbatim}
theorem finite_horizon_eq8 :
    (∀ b₁ ∈ Config Deq ballsB, ∀ b₂ ∈ Config Deq ballsB, b₁ ≠ b₂ →
        b₁.2 + b₂.2 < dist b₁.1 b₂.1)
    ∧ ∀ (q : E) (v : E), v ≠ 0 →
        ∃ b ∈ Config Deq ballsB, ∃ t : ℝ, dist (q + t • v) b.1 < b.2
\end{verbatim}
with \texttt{E} $=\R^3$ (Euclidean). The strict inequality in the first conjunct says that the closed balls are
pairwise disjoint, and the second conjunct says that every line meets an open ball, as in
Definition~\ref{def:catA}. A colon and the symbol $\in$ mean different things in Lean: \texttt{x : T} says that
\texttt{x} is a term of the type \texttt{T} (so \texttt{q : E} is a point of $\R^3$ and \texttt{t : ℝ} a real number),
while \texttt{b ∈ S} says that \texttt{b} belongs to the set \texttt{S}. \texttt{Config Deq ballsB} is a set, not a
type, so its elements are written with $\in$; \texttt{∀ b ∈ S, P} is short for \texttt{∀ b, b ∈ S → P}. The only axioms used are \texttt{propext}, \texttt{Classical.choice} and \texttt{Quot.sound}, the standard
axioms on which Mathlib rests. The list of axioms is printed by Lean itself, and it shows two things that are
absent: \texttt{sorryAx}, which would mark an unproved step, and \texttt{Lean.ofReduceBool}, which would mean that
part of the proof was evaluated by compiled code instead of being checked by the kernel. The ball lists in Lean are
generated from the data files of the search, and they agree with Table~\ref{tab:data} entry by entry.

For Theorems~\ref{thm:five} and~\ref{thm:seveneq} the lattice enters the statement. The statement of
Theorem~\ref{thm:seveneq} reads:
\begin{verbatim}
theorem finite_horizon_lat_eq7 (L : LatBasis Gi sG) :
    (∀ b₁ ∈ ConfigG L Dl ballsL, ∀ b₂ ∈ ConfigG L Dl ballsL, b₁ ≠ b₂ →
        b₁.2 + b₂.2 < dist b₁.1 b₂.1)
    ∧ ∀ (q v : E), v ≠ 0 →
        ∃ b ∈ ConfigG L Dl ballsL, ∃ t : ℝ, dist (q + t • v) b.1 < b.2
\end{verbatim}
Here \texttt{Gi} is an integer matrix and \texttt{sG} $=2000$ a positive integer with $\texttt{Gi}/\texttt{sG}=G_7$,
and an element \texttt{L} of \texttt{LatBasis Gi sG} is a triple of vectors $b_1,b_2,b_3\in\R^3$ with
$\langle b_i,b_j\rangle=(G_7)_{ij}$; \texttt{ballsL} is the list of the balls of Table~\ref{tab:seveneq}, centres in
lattice coordinates with denominator \texttt{Dl} $=2000$, and
\[
\texttt{ConfigG L D balls}=\{(B(C/D+n),\ r_n/r_d): (C,r_n,r_d)\in\texttt{balls},\ n\in\Z^3\},
\]
with $B=[b_1|b_2|b_3]$,
is the family of the balls on $\R^3/B\Z^3$. So the theorem holds for every basis with Gram matrix $G_7$, that is,
for $\Lambda_7$ in any position, and \texttt{exists\_finite\_horizon\_lat\_eq7} adds that such a basis exists (Lean
constructs one by the Cholesky decomposition of $G_7$). The general-lattice argument of Section~\ref{sec:proofs} is
formalised in the metric given by $G$. The statements for Theorem~\ref{thm:five} have the same form, with $G_5$,
\texttt{sG} $=$ \texttt{Dl} $=50000$ and the five balls of Table~\ref{tab:five}.

\paragraph{Dimension four.} Theorem~\ref{thm:d4} is proved with the same axioms, as
\begin{center}\small\texttt{Horizon.D4.T774.finite\_horizon\_774}\end{center}
(here \texttt{E} $=\R^4$, \texttt{DG} $=3\,000\,000$,
\texttt{balls} is the list of the $774$ balls in the format above, and \texttt{Config} is the $\Z^4$-periodic
family; the denominator $3\cdot10^6$ is a common multiple of $10^6$ and of the denominator $96$ of an earlier
development that the proof reuses):
\begin{verbatim}
theorem finite_horizon_774 :
    (∀ x ∈ Config DG balls, ∀ y ∈ Config DG balls, x ≠ y →
        x.2 + y.2 < dist x.1 y.1)
    ∧ ∀ q v : E, v ≠ 0 →
        ∃ x ∈ Config DG balls, ∃ t : ℝ, dist (q + t • v) x.1 < x.2
\end{verbatim}
The whole argument of Section~\ref{sec:proofs} for $\T^4$ is formalised, including Kronecker's theorem in the form
used there (a line is dense, modulo $\Z^4$, in a translate of the subspace orthogonal to its integer normals) and
the covering bound. The kernel checks all octree leaves and all $299\,151$ disjointness inequalities.
Corollary~\ref{cor:d4star} is \texttt{Horizon.D4.T774.finite\_horizon\_387}:
\begin{verbatim}
theorem finite_horizon_387 :
    balls387.length = 387
    ∧ (∀ x ∈ ConfigDst balls387, ∀ y ∈ ConfigDst balls387, x ≠ y →
        x.2 + y.2 < dist x.1 y.1)
    ∧ ∀ q v : E, v ≠ 0 →
        ∃ x ∈ ConfigDst balls387, ∃ t : ℝ, dist (q + t • v) x.1 < x.2
\end{verbatim}
where \texttt{ConfigDst balls387} $=\{(C/\texttt{DG}+\lambda,\ r_n/r_d):(C,r_n,r_d)\in\texttt{balls387},\
\lambda\in D_4^*\}$ is the $D_4^*$-periodic family of the $387$ balls. Lean proves that it equals
\texttt{Config DG balls}, by the argument of Section~\ref{sec:d4}: every ball of \texttt{balls} is matched, by a
kernel-checked computation, with a ball of \texttt{balls387} or its translate by $h$, and conversely. The ball
lists in Lean agree with \texttt{d4-774-balls.txt} and \texttt{d4-387-balls.txt} entry by entry.

\paragraph{Lower bounds.} Theorem~\ref{thm:lower} is proved with the same axioms:
\begin{center}\small
\begin{tabular}{ll}
(a) & \texttt{Horizon.LowerBounds.fewest\_balls\_any\_radii}\\
(b) & \texttt{Horizon.LowerBounds.fewest\_balls\_equal\_radii}\\
(c) & \texttt{Horizon.D2.d2\_one\_disk\_free}, \texttt{Horizon.D2.d2\_two\_equal\_disks}
\end{tabular}
\end{center}
For example,
\begin{verbatim}
theorem fewest_balls_equal_radii (m : ℕ) (hm : m ≤ 4) (c : Fin m → E3) (r : ℝ)
    (hr : 0 < r)
    (hdisj : ∀ (i j : Fin m) (n : Fin 3 → ℤ), (i ≠ j ∨ n ≠ 0) →
      2 * r ≤ dist (c i) (c j + zE n)) :
    ∃ q v : E3, v ≠ 0 ∧ ∀ (i : Fin m) (n : Fin 3 → ℤ) (t : ℝ),
      r ≤ dist (q + t • v) (c i + zE n)
\end{verbatim}
This reads as follows. The arguments in parentheses before the colon are the data and the hypotheses of the
theorem: \texttt{(x : T)} introduces \texttt{x} of type \texttt{T}, and a hypothesis is introduced the same way, its
type being the statement it asserts, under a name (\texttt{hm}, \texttt{hr}, \texttt{hdisj}) by which the proof refers
to it. So $m$ is a natural number with $m\le4$; \texttt{Fin m} is the set $\{0,\dots,m-1\}$, so
\texttt{c : Fin m → E3} is a list of $m$ centres $c_0,\dots,c_{m-1}$ in \texttt{E3} $=\R^3$ (Euclidean); $r>0$ is
the common radius. Similarly \texttt{n : Fin 3 → ℤ} is an integer vector $n\in\Z^3$, and \texttt{zE n} is $n$ as a
point of $\R^3$. The hypothesis \texttt{hdisj} says that $|c_i-(c_j+n)|\ge2r$ whenever $(i,n)\ne(j,0)$, that is, the
balls of radius $r$ about all the points $c_i+n$ have disjoint interiors (they may touch). The conclusion, after the
colon, is that there are a point $q$ and a direction $v\ne0$ such that every point $q+tv$ of the line is at distance
at least $r$ from every $c_i+n$, that is, the line misses all the open balls. Allowing $m<4$ covers configurations
with fewer balls. The statement of (a), \texttt{fewest\_balls\_any\_radii}, is the same with $m\le3$, a list of radii
\texttt{$\rho$ : Fin m → ℝ}, all positive, in place of $r$, and $\rho_i+\rho_j$ in place of $2r$. For (a) and (b) the Lean statements allow the balls to touch, as in Section~\ref{sec:lower}; disjoint closed
balls satisfy \texttt{hdisj}, and a line at distance at least $r$ from every centre is a free flight by
Definition~\ref{def:catA}, so they imply the theorem directly. The Lean development proves the normalisations (ordering of
the radii and of the centres, closest pair, signed coordinate permutations, reduction modulo $\Z^3$) and the soundness of each leaf type for real parameters;
the bisection trees are checked by kernel computation in chunks of at most $500$ leaves.

\subsection{How the examples were found}\label{sec:howfound}

The configurations were found by a computer search that improves a configuration step by step. For each direction
that is not yet blocked, it looks at the projection along that direction and finds the largest uncovered holes
between the projected disks; each hole is a family of free lines. It then moves the centres and changes the radii
slightly so as to shrink these holes, while keeping the balls disjoint. To find a good small move, the effect of the
move on the holes is approximated by linear functions, which turns the problem into a linear program, a standard
optimisation problem that computers solve quickly. These steps are repeated until no hole is left. To get to fewer
balls, the search deletes one ball from a configuration that works and repairs the result in the same way.

The four configurations in dimension $3$ came about as follows. For the seven balls of Theorem~\ref{thm:seven},
deleting and repairing led from a first configuration of $12$ balls to one of $8$ balls with a threefold symmetry, the cyclic
permutation of the coordinates; deleting its largest ball and repairing, with the symmetry kept, gave the seven
balls. The eight equal balls of Theorem~\ref{thm:eight} came from random starting positions, without any symmetry
(runs that imposed a symmetry had got stuck at $13$ balls). For Theorems~\ref{thm:five} and~\ref{thm:seveneq} the
shape of the lattice was a further variable of the search, given by its Gram matrix. The five balls of
Theorem~\ref{thm:five} came from a configuration on the face-centred cubic lattice; the seven equal balls of
Theorem~\ref{thm:seveneq} came from the seven balls of Theorem~\ref{thm:seven}, all set to a common radius, with the
lattice no longer fixed to $\Z^3$. (Deleting one ball from the eight equal balls of Theorem~\ref{thm:eight} and
freeing the lattice gave two more configurations of seven equal balls on lattices of the same kind.) In each case the
final positions were rounded to rational numbers and then proved by the certificates of Section~\ref{sec:proofs};
the search itself plays no role in the proofs.

The four-dimensional configuration was found by the same search, run on a torus $\R^4/\Lambda$ with $\Lambda$
similar to $D_4^*$, starting from $6$ random balls and inserting new balls on the free lines of the largest holes.
At $464$ balls (on that torus) all lines up to a certain length were blocked; deleting the balls that were not needed
left $387$. Each of them corresponds to two balls on $\T^4$, which gives the $774$ balls of Theorem~\ref{thm:d4}. The
search found the two large balls on $D_4^*$ by itself. An earlier construction had started from a skeleton chosen by
hand, the two large balls and six balls at the deep holes of $D_4^*$, and filled its holes with $973$ small balls,
$981$ balls in all. A first attempt with a different skeleton had needed $28\,960$ balls.
The certificates for the
lower bounds (Theorem~\ref{thm:lower}) were found by the bisection described in its proof. The search scripts are
included in \cite{repo}; the proofs do not depend on them.

\FloatBarrier

\section*{Tool and computational resource disclosure}

Following the Leiden Declaration on Artificial Intelligence and Mathematics \cite{Leiden}, we state which AI tools
were used, for what purpose, and how their output was checked.

\paragraph{Sections 1--\ref{sec:more_drawings}.} The construction of Section~2 was found by the second author by
hand in 2012, and its computations were done with his own GNU Octave program; no AI tools were used. The text of
Sections~1--\ref{sec:more_drawings} was written by the second author without AI assistance (except for spell
checking and a minor regrouping of some images in
Section~\ref{sec:more_drawings}); the first author made a few small corrections.

\paragraph{The AI system.} The only AI system used is Claude (Anthropic), through Claude Code, a command-line agent
that reads and writes files and runs programs, on a dedicated cloud virtual machine. The work took place between
July and October 2026; the model was Claude Opus~5 until mid-September and Claude Opus~5.5 afterwards.

\paragraph{What the AI system did.} Directed by the first author, Claude designed and ran the computer searches that
found the configurations of Theorems~\ref{thm:seven}, \ref{thm:eight}, \ref{thm:five}, \ref{thm:seveneq}
and~\ref{thm:d4} and the bisection search behind Theorem~\ref{thm:lower}. It designed the exact certification of all
theorems and corollaries of Section~\ref{sec:few}, and wrote the Lean~4 formalisation (the formal statements, all
proofs, and the programs that generate the certificates). It also computed the numerical values and produced the figures of Section~\ref{sec:few},
drafted most of the text of Section~\ref{sec:few} and of this disclosure, suggested references, and formatted the reference
list. In this sense the results of Section~\ref{sec:few} are AI-generated.

\paragraph{What the authors did.} The second author supplied the problem, its motivation and the first construction.
The first author posed the questions of Section~\ref{sec:few}, set the standard of proof (exact arithmetic and a Lean
proof for every theorem), steered the searches, decided which results enter the paper, wrote part of the text of Section~\ref{sec:few} and revised the parts drafted by
Claude, compared the Lean statements of the theorems with their statements in the paper, and reran the complete Lean
verification.

\paragraph{How the results were checked.} Every theorem and corollary of Section~\ref{sec:few} is
proved in Lean~4 (version
4.33.0-rc1, Mathlib commit \texttt{1f8806b}), using only the standard axioms \texttt{propext}, \texttt{Classical.choice}
and \texttt{Quot.sound} and without \texttt{native\_decide}, so all computations are carried out by the Lean kernel. For Theorem~\ref{thm:lower}(a),(b), Lean proves the variant
described in Section~\ref{sec:lower}, and the short step from it to the theorem is done by hand.
The correctness of the theorems therefore depends neither on the AI system nor on our programs, but only on the Lean
kernel and on the formal statements saying what the paper says; Section~\ref{sec:lean} lists them and displays several, a script in the repository prints all of them, and the data
in Lean agree with Tables~\ref{tab:data} and~\ref{tab:latdata} and the files \texttt{d4-774-balls.txt} and
\texttt{d4-387-balls.txt}. The floating-point values,
the figures, the description of the search and the expository text are not formally verified.

\paragraph{Responsibility.} The authors take full responsibility for the correctness of all arguments and results
and for the citations to prior work. The AI system is not an author.

\paragraph{Code and data.} The programs, the Lean sources, the certificates and the scatterer data are available at \cite{repo}.

\end{document}